\documentclass[11pt]{amsart}
\usepackage[paperwidth=7in, paperheight=10in, margin=.875in]{geometry}
 \usepackage[backref,colorlinks,linkcolor=red,anchorcolor=green,citecolor=blue]{hyperref}
\usepackage{amsfonts,amssymb}
\usepackage{amsmath,bbm}
\usepackage{mathrsfs} 
\usepackage{graphicx}
\graphicspath{ {./images/} }
\usepackage{cite}
\usepackage{enumerate}
\usepackage{tikz}
\usepackage{caption}
\usepackage{easyReview}
\usepackage{dsfont}
\usepackage[]{algorithm2e, float}
\numberwithin{equation}{section}
\newtheorem{thm}{Theorem}[section]

\newtheorem{prop}[thm]{Proposition}
\newtheorem{cor}[thm]{Corollary}

\theoremstyle{remark}

\theoremstyle{definition}

\newtheorem{rem}[thm]{Remark}

\makeatletter
\@namedef{subjclaame@2020}{\textup{2020}}
\makeatother
\allowdisplaybreaks
\begin{document}
 \title[FPT and FET moments of Continuous Markov Processes ]{Explicit Moment  Formulas for First-Exit Times of Continuous Markov Processes }
\author[E. Di Nardo]{Elvira Di Nardo$^{\ast}$}
\address{$^{\ast}$ Dipartimento di Matematica \lq\lq G. Peano\rq\rq, Universit\`a degli Studi di Torino, Via Carlo Alberto 10, 10123 Torino, Italy}
\email{elvira.dinardo@unito.it }
          %For each author, make a block with the following macros:
\author[G. D'Onofrio]{Giuseppe D'Onofrio$^{\dagger}$}
\address{$^{\dagger}$ Dipartimento di Scienze Matematiche, Politecnico di Torino, Corso Duca degli Abruzzi, 24, 10129 Torino, Italy}
\email{giuseppe.donofrio@polito.it}
\author[A. Lanteri]{Alessandro Lanteri$^{\ast\ast}$}
\address{$^{\ast\ast}$Dipartimento di Economia e Statistica \lq\lq Cognetti de Martiis\rq\rq, Universit\`a degli Studi di Torino, Lungo Dora Siena, 100A, 10153 Torino, Italy}
\email{alessandro.lanteri@unito.it }        

         \pagestyle{myheadings}  
\begin{abstract}
In this paper we study the first-passage time through a constant boundary and the first-exit time from a strip for one-dimensional Markov processes with continuous sample paths. We provide a general method to compute moments and cumulants of any order from the Laplace transform of the first-passage time density, in both the one-boundary and the two-boundary case. The method relies on the algebra of formal power series and on properties of Bell polynomials, and avoids the inversion of the Laplace transform. As an application, we derive explicit expressions for the Ornstein–Uhlenbeck and CIR processes and the geometric Brownian motion.
\end{abstract}
         \maketitle


\section{\label{sec:level0}
Introduction }

The first-passage-time (FPT) problem consists in finding the distribution of the random variable (rv) 
$T$, defined by
\begin{equation}\label{12}
T=\begin{cases} \inf\{t\geq \tau:X(t)>S(t)\},& X(\tau)=x_{\tau}<S(\tau),\\
\inf\{t\geq \tau:X(t)<S(t)\},& X(\tau)=x_{\tau}>S(\tau),\\
\end{cases}
\end{equation}
representing the time the stochastic process $X(t)$ crosses the threshold $S(t)$ for the first time. 
The problem is a classical one: the first-passage problem for one-dimensional diffusion processes with continuous sample paths was already investigated, for instance, by Siegert in 1951 \cite{Siegert1951}, and has attracted considerable interest over the decades because of its numerous applications (see for instance \cite{redner} and 
\cite{MetzlerOshaninRedner2014}). Unfortunately, closed-form expressions for the first-passage time density are available only for a very limited number of choices of stochastic processes and boundary configurations. In most cases, attention has focused on deriving the Laplace transform of the density or, at most, some moments of the random variable $T$.

In two seminal papers, Kent \cite{Kent1980,Kent82} showed that the first-passage time of a one-dimensional diffusion admits an exact representation as an infinite convolution of mixtures of exponential distributions, whose parameters are determined by the eigenvalues of the infinitesimal generator of the process. Along these lines, several contributions have addressed specific processes, including the Ornstein–Uhlenbeck (OU)  \cite{alili_patie, jiang2021multiple}, geometric Brownian motion (GBM) \cite{byczkowski2006GBM}, and Cox–Ingersoll–Ross (CIR) processes \cite{Linetsky}. However, the relevant eigenvalues are rarely available in closed form. Consequently, research has largely focused on other directions like deriving integral equations \cite{buo_integral, jaimez1995note}, investigating asymptotic properties of first-passage time densities and moments \cite{Abundo04072021, baldi1995exact, martin2011first, giorno1990, gerhold2020running,byczkowski2013hitting}, and establishing bounds \cite{borovkov2005explicit, downes2008first, caramellino2002sharp, potzelberger2001boundary}, typically for specific processes or boundaries.

Even less explored is the problem of determining the first-exit time (FET) of a stochastic process from an interval  \cite{MR1718867}, defined as the random variable $T_{ab}=\inf\{t\geq\tau : X(t)\notin\big(a(t),b(t)\big)\}$ with $ a(\tau)<X(\tau)=x_\tau<b(\tau)$. In this setting, closed-form results are even scarcer, although some attempts to tackle the problem can be found in the literature \cite{abundo2000first, nobile2006two, d2019asymptotics,  he2022exact, sacerdote2014joint, lin1998double, fusai2000corridor, Grebenkov2015}.

More recently, two of the present authors introduced an approach, based on the algebra of formal power series, to derive the cumulants and moments of the FPT for the CIR and GBM processes \cite{di2023approximating, MR4159245}. In the present work, we extend this technique to a broad class of  processes and further address the two-boundary problem. In particular, we consider the class of continuous, time-homogeneous Markov processes including diffusion processes, and those with suitable reflection mechanisms. We derive explicit
series expressions  for the moments and cumulants of arbitrary order in both the one- and two-boundary settings for constant $S, a$ and $b$. We also provide alternative representations of the Laplace transform of the FPT density. As applications, we investigate the downcrossing problem for the CIR process and the full first-exit problem for the OU process.
The latter process remains an active research topic and was the object of some debate in the past (\cite{LeblancRenaultScaillet2000, going2003clarification}).

Although classical, the problem continues to attract significant research interest. A comprehensive review of the literature would be beyond the scope of this paper; we therefore limit ourselves to mentioning some of the most recent contributions \cite{albano2023first,di2025exactly, giorno2021first, jiang2021multiple, ahari2025boundary, HerrmannMassin2020, taillefumier2013phase, ray2022expediting, desmettre2026first, di2024first, LiptonKaushansky2020}. In doing so, we deliberately leave aside the extensive literature on processes with jumps, such as Lévy processes, as well as on stochastic dynamics with resetting, which have gained considerable attention in recent years but are not considered in the present work.

The availability of moments and cumulants of arbitrary order is of interest in its own right. The first few cumulants already provide relevant information on the shape of the FPT density: the coefficient of variation reveals overdispersion or underdispersion with respect to the exponential distribution, while the third and fourth standardized cumulants quantify its asymmetry and tailedness \cite{McCullagh}. The problem of recovering a pdf from its cumulants is well known in the literature, mainly through the Edgeworth expansion \cite{Kendall,McCullagh}, which corrects a Gaussian approximation by means of Hermite polynomials. For the FPT rv, a Gaussian reference may be inadequate, since the FPT is a positive random variable and its pdf is typically right-skewed and heavy-tailed.  Thus a reference density supported on the positive half-line is a better choice, as in the Laguerre–Gamma expansion \cite{MR4159245}. The resulting approximating function integrates to one for any order of the expansion and shares the same moments as the FPT pdf up to the truncation order \cite{provost2016distribution}. Knowledge of the cumulants is also useful for statistical inference when FPT data are observed:
 model parameters can be estimated by the method of moments, as proposed for the OU process in \cite{Inoue1995} and, more recently, for arithmetic Brownian motion and GBM in \cite{Xiang2026}, using $k$-statistics as unbiased estimators of the cumulants \cite{Kendall}, or by a maximum likelihood procedure based on the approximating density \cite{di2023approximating}. Finally, an acceptance--rejection-like algorithm relying on the same approximation has been proposed in \cite{di2024orthogonal}; it allows the generation of FPT data even when their distribution is not known in closed form.
 
The rest of the paper is organized as follows. Section~2 recalls the formal power series framework linking the Laplace transform of the FPT pdf to moments and cumulants. Section~3 addresses the one-boundary problem, with applications to the GBM and to the CIR process, including the downcrossing case. Section~4 extends the results to the two-boundary FET problem, with an application to the GBM. Section~5 is devoted to the OU process, for both the FPT and the FET. Appendix A collects the formal power series identities used throughout the paper.
%%%%%%%%%%%%%%%%%%%%%%%%%%%%%%%%%%%%%%%%
%%%%%%%%%%%%%%%%%%%%%%%%%%%%%%%%%%%%%%%%%%%

%%%%%%%%%%%%%%%%%%%%%%%%%%%%%%%%%%%%%
\section{\label{sec:level1}
Formal power series and the FPT problem}
%%%%%%%%%%%%%%%%%%%%%%%%%%%%%%%%%%%%%
 Consider the problem \eqref{12} with $S(t)=S,$ and $\tau=0.$ Denote by $g(t)=\frac{d}{d t}\mathbb{P}\{T \leq t\}$ the pdf of the FPT rv $T$ as defined in (\ref{12}). Its Laplace transform $\tilde{g}(z)$ is such that
$\tilde{g}(z)=1$ if $x_{0} \equiv S$.
Let $\tilde{g}(z)$ denote a formal power series \cite{EC}, given by
\begin{equation}
\tilde{g}(z)= 1 + \sum_{k \geq 1} \tilde{g}_k \frac{z^k}{k!} \in {\mathbb R}[[z]],   
\label{fps}
\end{equation}
where ${\mathbb R}[[z]]$ is the ring of formal power series with real coefficients. In this setting, the logarithm of $\tilde{g}(z)$ is well defined and admits the representation
\begin{equation}
\log \tilde{g}(z)=\sum_{k \geq 1} \tilde{c}_k \frac{z^k}{k!},
\label{cgf}
\end{equation}
with coefficients $\{\tilde{c}_k\}_{k \geq 1}$ referred to as the formal cumulants of the sequence $\{\tilde{g}_k\}_{k \geq 0}$. Several identities express cumulants in terms of the coefficients $\tilde{g}_k$ (see, e.g., \cite{DiNardo}). In particular, they can be written via the logarithmic (partition) polynomials ${P_k}$ \eqref{lppegf} as
\begin{equation}
\tilde{c}_k = P_k(\textcolor{blue}{1},\tilde{g}_1, \ldots, \tilde{g}_{k}), \qquad k \geq 1.
\label{cummombis}
\end{equation}
%where
%\begin{equation}
%P_k(x_1, \ldots, x_{k}) = %\sum_{j=1}^k (-1)^{j-1} (j-1)! B_{k,j}%(x_1, \ldots, x_{k-j+1}),
%\label{logpol}
%\end{equation}
%and ${B_{k,j}}$ are the partial %exponential Bell polynomials %\cite{EC}. 
The inverse relations of \eqref{cummombis} are
\begin{equation}
\tilde{g}_k=Y_k(\tilde{c}_1, \ldots, \tilde{c}_k)
\label{(comexpBell)}
\end{equation}
with ${Y_k}$ denoting the complete  (exponential) Bell polynomials \eqref{cBp}.

The logarithmic and complete Bell polynomials together provide the algebraic framework for passing between moments and cumulants. Specifically, if $\tilde{g}(z)$ is the Laplace transform of a pdf $g(t)$ and is analytic in a neighborhood of $z=0$, then from the Taylor expansion of \eqref{fps} about $0$ one has $\tilde{g}_0=1$ and
\begin{equation}
\tilde{g}_k=(-1)^k \mathbb E[T^k], \qquad k \geq 1.
\label{mom1}
\end{equation}
Hence, cumulants of arbitrary order ${c_k(T)}$ exist (see \cite{Abate96}). Moreover, combining \eqref{cummombis} and \eqref{mom1} yields
\begin{equation}
\tilde{c}_k = (-1)^k P_k(\textcolor{blue}{1},\mathbb E[T], \ldots, \mathbb E[T^k]) = (-1)^k c_k(T), \qquad k \geq 1.
\label{cummomter}
\end{equation}

Conversely, given the cumulants $\{c_k(T)\}_{k \geq 1}$, the moments of $T$ may be recovered either from the inverse relations \eqref{(comexpBell)}:
\begin{equation}
\mathbb E[T^k] = Y_k(c_1(T), \ldots, c_k(T)), \qquad k \geq 1,
\label{momcum}
\end{equation}
or from the classical recursive formula \cite{DiNardo2006}:
\begin{equation}
\mathbb E[T^k] = c_k(T) + \sum_{i=1}^{k-1} \binom{k-1}{i-1}
c_{i}(T) \mathbb E[T^{k-i}].
\label{recumom}
\end{equation}
Moment calculations via derivatives of the Laplace transform of the FPT pdf are well established in the literature. Because of their complexity, results have typically been limited to mean and variance, with closed forms available only in a few cases (see for example \cite{di2023approximating} for the GBM, 
\cite{cerbone1981mean, veestraeten2015recursion, ricciardi1988first} for the OU,  \cite{masoliver2012first, dit2006} for the CIR and \cite{Lanska1994, DOnofrio2018} for the Jacobi process).
Similarly, the expansion of the Laplace transform $\tilde{g}(z)$ as in \eqref{fps} presents many difficulties. When $\tilde g(z)$ is given as the ratio of two functions that are analytic in a neighborhood of the origin, with the denominator not vanishing at zero, the ratio itself is analytic at $z=0$. Therefore, $\tilde g(z)$ admits a power series expansion of the form \eqref{fps}, as shown in the next sections.
%--------------------------------------------------------
\section{One-boundary FPT moments and cumulants}
%-------------------------------------------------------
Let $X(t)$ be a one-dimensional temporally homogeneous Markov process with continuous sample paths a.s., with transition density 
$$f(y,t\mid x)= f(y,t+s\mid x,s)  = \frac{{\rm d}}{{\rm d}y} {\mathbb P}[X(t+s) \leq y \mid X(s)=x]$$
and Laplace transform 
\begin{equation}
\tilde{f}(z) = \int_0^{\infty} e^{-zt} f(y,t \mid x) {\rm d} t = \begin{cases} u(z,x) u_1(z,y), & y > x,\\
v(z,x) v_1(z,y),& y < x.\\
\end{cases}
\label{ratio1}
\end{equation}
From the Fortet equation, which relates the transition pdf to the FPT pdf  
$$
f(x,t \mid x_0) = \int_0^t f(x,t-\tau \mid S)\, g(S,\tau \mid x_0)\, d\tau, \quad \mbox{ for } x > S>x_0,
$$ 
together with the properties of the Laplace transform of a convolution \cite{MR1718867}
we have 
\cite{darling1953first}
\begin{equation}
\tilde{g}(z) = \begin{cases} \displaystyle{\frac{u(z,x_0)}{u(z,S)}}, & x_0<S,\\
\displaystyle{\frac{v(z,x_0)}{v(z,S)}},& x_0>S,\\
\end{cases}
\label{ratio}
\end{equation}
where $u$ and $v$ are given in \eqref{ratio1}.
To simplify the notation, in what follows we write
\begin{equation}
\tilde g(z)=\frac{\pi(z,x_0)}{\pi(z,S)},
\label{ratiogen}
\end{equation}
with the convention
$$
\pi(z,y)=
\begin{cases}
u(z,y), & x_0<S,\\
v(z,y), & x_0>S.
\end{cases}
$$
The class of continuous, time-homogeneous Markov processes is quite broad, encompassing, for instance, diffusion processes, including those with suitable reflection mechanisms.
\begin{rem}
For a nonnegative rv $T,$ possibly taking values in $[0,\infty]$, the Laplace transform at $z=0$ satisfies
$\tilde{g}(0)= \mathbb{P}(T<\infty).$
When $\mathbb{P}(T<\infty)=1$, cumulants $\{c_k(T)\}$ are given in  \eqref{cummomter}. 
However, if $p=P(T<\infty)<1$, then $\log\tilde g(0)=\log p<0$, so that
$\log\tilde g(z)$ has a nonzero constant term and is no longer the cumulant
generating function \eqref{cgf} of $T$. In this case, the standard cumulant interpretation breaks down, but one can instead work with the conditional distribution of $T$ given $\{T<\infty\}$ and consider
$\tilde{g}(z)/p = {\mathbb E}[e^{-zT} | T < \infty]$ whose logarithm yields the cumulants of $T$ conditioned on $T<\infty$. Therefore, without loss of generality throughout the paper, we assume that
$\mathbb{P}(T<\infty)=1.$ 
If $p=\mathbb{P}(T<\infty)<1$, all subsequent results continue to hold after re-normalizing $\tilde g(z)$ by $p$.
\end{rem}

%---------------------------------------------------------------
%\subsection{Computing the FPT moments and cumulants}
%---------------------------------------------------------------
If $\pi(z,y)$ in \eqref{ratiogen} admits a power series expansion, the coefficients $\tilde{g}_k$ in \eqref{fps} can be obtained without computing iterated derivatives. Indeed, if $\pi(0,y)=1$, the coefficients of $1/\pi(z,y)$ can be recovered by means of the partial Bell polynomials \eqref{inv_exp} and \eqref{inv_ord}. As a consequence, the FPT moments admit closed-form expressions. 

We distinguish between two cases, according to whether the computations are more conveniently carried out by expanding $\pi$ as an exponential generating function (egf) \eqref{expgf} or as an ordinary generating function (ogf) \eqref{ordgf}. For instance, the GBM and the stochastic logistic growth model of \cite{catanzaro2026gamma} fall into the first case, whereas the OU process is an example of the second.  

\begin{prop}\label{prop2.1}
If $\pi(z,y)$ in \eqref{ratiogen} admits an egf expansion  \eqref{expgf}
\begin{equation}
\pi(z,y)=\sum_{j \ge 0} \tilde{\pi}_j(y)\frac{z^j}{j!}, \qquad \tilde{\pi}_0(y)=1
\label{uvexp}
\end{equation}
then 
\begin{equation}
{\mathbb E}[T^k]
=
(-1)^k \left[\tilde \pi_k(x_0)
+
\sum_{j=1}^k
\binom{k}{j}\,
\tilde \pi_{k-j}(x_0)\,
r_{j}(S) \right], \quad k\geq 1
\label{momT}
\end{equation}
with  
\begin{equation}
r_j(S)
=
\sum_{i=1}^j
(-1)^i\, i!
B_{j,i}\bigl(
\tilde \pi_1(S),\ldots,\tilde \pi_{j-i+1}(S)
\bigr), \qquad j \geq 1
\label{pidef}
\end{equation}
and $\{B_{j,i}\}$ partial exponential Bell polynomials \eqref{def_expBp}. 
\end{prop}
\begin{proof}
Since $\pi(0,S)=1,$ the series $\pi(z,S)$ has multiplicative inverse in the ring of
formal power series (see Appendix A.3) such that 
$$
\frac{1}{\pi(z,S)}=\sum_{j\ge 0} r_j(S)\frac{z^j}{j!},$$
with $r_j(S)$ given in \eqref{pidef} and $r_0(S)=1.$
Using the Cauchy product \eqref{Cauchyproductegf} for egfs, we have
$$
\tilde g(z)
=
\left(\sum_{\ell\ge 0} \tilde \pi_\ell(x_0)\frac{z^\ell}{\ell!}\right)
\left(\sum_{j\ge 0}r_j(S)\frac{z^j}{j!}\right) = \sum_{k\ge 0}
\left[
\sum_{j=0}^k \binom{k}{j}
\tilde \pi_{k-j}(x_0)\, r_j(S)
\right]\frac{z^k}{k!}.
$$
Since $r_0(S)=1$, the claim follows by identifying the coefficients
$\{\tilde g_k\}_{k\ge1}$ and using \eqref{mom1}.
\end{proof}
If $\pi(z,y)$ in \eqref{ratiogen} has an exponential form, \eqref{momT} can be further simplified, as shown in the next corollary. 
\begin{cor}
If $\pi(z,y)=\exp \left\{ p(y) [h(z,y)-1] \right\}$
with $p(y)$ a suitable function of $y$ and 
\begin{equation}
h(z,y)=1+\sum_{j \geq 1} h_{j}(y) \frac{z^j}{j!} \quad 
\label{uvexpexp}
\end{equation}
then 
\begin{equation}
{\mathbb E}[T^k] = (-1)^k Y_k (\tilde{c}_1, \ldots, \tilde{c}_{k})
\label{momFPTexp}
\end{equation}
where $Y_k$ denotes the $k$-th complete exponential Bell polynomial
\eqref{cBp} and
\begin{equation}
\tilde{c}_j=p(x_0)h_j(x_0)-p(S)h_j(S), \qquad j \geq 1. 
\label{qj}
\end{equation}
\end{cor}
\begin{proof}
From \eqref{ratiogen} and the definition of the complete Bell polynomials \eqref{defCBp}, we have
\begin{eqnarray}\label{gtilde_GBM}
\tilde{g}(z)  & = &  \exp\left\{
p(x_0)[h(z,x_0)-1]-p(S)[h(z,S)-1]
\right\}  \nonumber \\
& = & \exp\left\{
\sum_{j\ge1}
\bigl[
p(x_0)h_j(x_0)-p(S)h_j(S)
\bigr]
\frac{z^j}{j!}
\right\} =
\exp\left\{
\sum_{j\ge1}\tilde{c}_j\frac{z^j}{j!} \right\}  \nonumber\\
& = & \sum_{k\ge0}
Y_k(\tilde{c}_1,\ldots,\tilde{c}_k)\frac{z^k}{k!}.
\end{eqnarray} 
Comparing the coefficients in \eqref{gtilde_GBM} with \eqref{fps} gives \(\tilde g_k=Y_k(\tilde{c}_1,\ldots,\tilde{c}_k)\), with $\{\tilde{c}_j\}$ in \eqref{qj}. Equation \eqref{momFPTexp} then follows from \eqref{mom1}.
\end{proof}
\begin{prop} \label{Cor2.4}
If $\pi(z,y)$ in \eqref{ratiogen} admits an ogf expansion \eqref{ordgf}
with coefficients $\{\tilde{\pi}_j(y)\}$
and $\tilde{\pi}_0(y)=1,$ then 
\begin{equation}
\mathbb E[T^k]
=
(-1)^k k! \left[ \tilde \pi_k(x_0)
+
\sum_{j=1}^k
\tilde \pi_{k-j}(x_0)\,r_j(S) \right],  \quad k\geq 1
\label{momTo}
\end{equation}
where
\begin{equation}
r_j(S)
=
\sum_{i=1}^j
(-1)^i
B^{(o)}_{j,i}
\bigl(
\tilde \pi_1(S),\ldots,\tilde \pi_{j-i+1}(S)
\bigr),
\qquad j\ge1,
\label{riBord}
\end{equation}
and $\{B^{(o)}_{j,i}\}$ are the partial ordinary Bell polynomials \eqref{def_ordBp}
\end{prop}
\begin{proof}
Since $\tilde \pi_0(S)=1$, the ogf $\pi(z,S)$ has multiplicative inverse in the ring of formal power series (see Appendix A.3) such that 
$$
\frac{1}{\pi(z,S)}
=
\sum_{j\ge0}r_j(S)z^j,
$$
with $r_j(S)$ given in \eqref{riBord} 
and $r_0(S)=1.$
By the Cauchy product \eqref{Cauchyproductogf}, we have  
$$
\tilde g(z) =
\left(\sum_{\ell\ge0}\tilde \pi_\ell(x_0)z^\ell\right)
\left(\sum_{j\ge0}r_j(S)z^j\right) = \sum_{k\ge0}
\left[
\sum_{j=0}^k
\tilde \pi_{k-j}(x_0)r_j(S)
\right]z^k.
$$
Since $r_0(S)=1,$
identifying the coefficients of $z^k$ in \eqref{fps} gives
$
\tilde g_k=k!\sum_{j=0}^{k}\tilde\pi_{k-j}(x_0)\,r_j(S),$ for $k\ge1,$
and the claim follows from \eqref{mom1}.
\end{proof}
\begin{rem}
\label{rem2.3}
Suppose $\pi(z,y)$ is an egf. If $\tilde\pi_0(y)\neq 1$, write
$$
\pi(z,y)
=
\tilde\pi_0(y)
\left(
1+\sum_{j\ge1}
\frac{\tilde\pi_j(y)}{\tilde\pi_0(y)}
\frac{z^j}{j!}
\right).
$$
Set
$
\widehat\pi_j(y):=\tilde\pi_j(y)/\tilde\pi_0(y),$  for $j\ge0.$ Then $\widehat\pi_0(y)=1$ and
$$
\tilde g(z)
=
\frac{\pi(z,x_0)}{\pi(z,S)}
=
\frac{\tilde\pi_0(x_0)}{\tilde\pi_0(S)}
\frac{
1+\sum_{j\ge1}\widehat\pi_j(x_0)\frac{z^j}{j!}
}{
1+\sum_{j\ge1}\widehat\pi_j(S)\frac{z^j}{j!}
}.
$$
Since $\tilde g(0)=1$, we have
$
\tilde\pi_0(x_0)/\tilde\pi_0(S)=1.
$ Hence the constant terms cancel in the ratio and
$$
\tilde g(z)
=
\frac{
1+\sum_{j\ge1}\widehat\pi_j(x_0)\frac{z^j}{j!}
}{
1+\sum_{j\ge1}\widehat\pi_j(S)\frac{z^j}{j!}
}.
$$
Therefore all previous formulas remain valid after replacing
$\tilde\pi_j(y)$ with $\widehat\pi_j(y)$. A similar normalization argument holds in the case $\pi(z,y)$ is an ogf.
\end{rem}
For $k=1,$ we have $ r_1(S)= - \tilde{\pi}_1(S)$ both in \eqref{pidef} and \eqref{riBord}. Therefore, from \eqref{momT} and \eqref{momTo}, the mean FPT is given by
$${\mathbb E}[T] = \tilde{\pi}_1(S) - \tilde{\pi}_1(x_0).$$
For $k \geq 2,$ an alternative way to compute the moments \eqref{momT} and \eqref{momTo} consists in using a recursive construction. 
\begin{prop}
\label{Cor2.5}
For $k \geq 2$ we have  
${\mathbb E}[T^k] = (-1)^k \tilde{g}_k$ with
\begin{equation}
\tilde g_k
=
\tilde \pi_k(x_0)
- \tilde \pi_k(S)
- \sum_{j=1}^{k-1}\binom{k}{j}\,\tilde \pi_j(S)\,\tilde g_{k-j}
\label{recLT}
\end{equation}
if $\pi(z,y)$ in \eqref{ratiogen}  admits an egf expansion
\eqref{expgf}, or
\begin{equation}
\tilde g_k
= k! \bigg( \tilde{\pi}_k(x_0)
- \tilde{\pi}_k(S) - \sum_{j=1}^{k-1}
\tilde{\pi}_j(S)\,
\frac{\tilde g_{k-j}}{(k-j)!} \bigg)
\label{recgord}
\end{equation}
if $\pi(z,y)$ in \eqref{ratiogen}  admits an ogf expansion
\eqref{ordgf}.
\end{prop}
\begin{proof}
From \eqref{ratiogen} we have
$\pi(z,S)\,\tilde g(z)= \pi(z,x_0).$
From \eqref{fps}, applying the Cauchy product formula \eqref{Cauchyproductegf} if $\pi$ is an egf or \eqref{Cauchyproductogf} if $\pi$ is an ogf, and equating coefficients of equal powers of $z$, we obtain
\begin{equation}
\sum_{j=0}^{k}\binom{k}{j}\,\tilde \pi_j(S)\,\tilde g_{k-j}
=
\tilde \pi_k(x_0),
\label{C1}
\end{equation}
in the exponential case, or
\begin{equation}
\sum_{j=0}^{k} \tilde \pi_j(S)\,\frac{\tilde g_{k-j}}{(k-j)!}
=
\tilde \pi_k(x_0),
\label{C2}
\end{equation}
in the ordinary case, for $k\ge 0$.
Separating the terms corresponding to $j=0$ and $j=k$, and recalling that $\tilde \pi_0(S)=1$, the recursions \eqref{recLT}  and \eqref{recgord} follow from \eqref{C1} and \eqref{C2},  respectively.
\end{proof}
When computing the moments, it is convenient to first determine the coefficients $\{\tilde{g}_k\}$  of the Laplace transform expansion using 
\eqref{recLT} (or \eqref{recgord}) and then recover the moments via \eqref{mom1}.
Since 
\begin{equation}
\log \tilde g(z)=\log \pi(z,x_0)-\log \pi(z,S)
\label{(gfcum)}
\end{equation}
the egf and ogf expressions of the function $\pi$ are also useful for computing the FPT cumulants  by combining the corresponding expansions
of $\log \pi$.
Indeed equations \eqref{fps}, \eqref{cgf}, \eqref{cummombis} and \eqref{cummomter} yield the following result. 
\begin{prop} 
\label{prop2.6}
If $\pi(z,y)$ in \eqref{ratiogen}  admits either an egf expansion
\eqref{expgf} or an ogf expansion \eqref{ordgf} with $\pi(0,y)=1,$ then the cumulants of $T$
are given by
\begin{equation}
c_k(T)=(-1)^k\left[l_k(x_0)- l_k(S)\right],
\qquad k\ge1,
\label{cumuv}
\end{equation}
where
$$
l_k(y)
=
\begin{cases}
P_k\bigl(\tilde\pi_0(y),\tilde\pi_1(y),\ldots,\tilde\pi_k(y)\bigr),
& \text{if $\pi$ is an egf}, \\
k! P_k^{(o)}
\bigl(\tilde\pi_0(y),\tilde\pi_1(y),\ldots,\tilde\pi_k(y)\bigr),
& \text{if $\pi$ is an ogf}.
\end{cases}
$$
Here $P_k$ denotes the $k$-th logarithmic polynomial \eqref{lppegf} for egfs, while $P_k^{(o)}$ denotes the $k$-th ordinary
logarithmic polynomial \eqref{lppogf}
for ogfs.
\end{prop}
\begin{proof}
The results follow from \eqref{(gfcum)} identifying coefficients in \eqref{cgf}. Indeed
if $\pi$ is an egf, we have (see Appendix A.4)
$$
\log\pi(z,y)
=
\sum_{k\ge1}
P_k\bigl(\tilde\pi_0(y),\tilde\pi_1(y),\ldots,\tilde\pi_k(y)\bigr)
\frac{z^k}{k!}.
$$
If $\pi$ is an ogf, we have  (see Appendix A.4) 
$$
\log\pi(z,y)
=
\sum_{k\ge1}
P_k^{(o)}
\bigl(\tilde\pi_0(y),\tilde\pi_1(y),\ldots,\tilde\pi_k(y)\bigr)
z^k
=
\sum_{k\ge1}
k!\,P_k^{(o)}
\bigl(\tilde\pi_0(y),\ldots,\tilde\pi_k(y)\bigr)
\frac{z^k}{k!}.
$$
Since \(\pi(0,y)=1\) in both cases, the constant term of \(\log\pi(z,y)\) is zero.
\end{proof}

If $\pi(z,y)=\exp \left\{ p(y) [h(z,y)-1] \right\}$,  \eqref{cumuv} can be further simplified. 
\begin{cor} \label{cor2.6}
If $\pi(z,y)=\exp \left\{ p(y) [h(z,y)-1] \right\}$ we have
\begin{equation}
c_k(T)= (-1)^k [p(x_0) h_k(x_0) -p(S) h_k(S)], \qquad k \geq 1.
\label{cumuv1}
\end{equation}
\end{cor}
\begin{rem}
When $\pi$ admits an exponential representation, cumulants have a simpler
structure than moments. Indeed, in this case cumulants are given by simple linear expressions in the coefficients of the exponential representation (see Corollary \ref{cor2.6}), whereas moments involve nonlinear combinations of the same coefficients through Bell polynomials or recursive relations. 
\end{rem}

\subsection{Geometric Brownian motion} Let $X(t)$ be the geometric Brownian motion solution of
$$
{\rm d}X(t)=\mu X(t)\,{\rm d}t+\sigma X(t)\,{\rm d}W(t), 
\qquad X(0)=x_0>0
$$
with $\mu \in \mathbb R$ and $\sigma > 0$.
Set $\frak{m} := \mu - \frac{\sigma^2}{2}.$ The hitting of the boundary is certain, i.e. ${\mathbb P}(T<\infty)=1,$ whenever $\frak{m}>0$ in the upward case ($x_0<S$), and $\frak{m}<0$ in the downward case ($x_0>S$). The case $\frak{m}=0$ is not considered here, since the FPT Laplace transform is not analytic at zero.

Suppose first $x_0<S$. The FPT Laplace transform can be written in the ratio form \eqref{ratio} by choosing \cite{MR1912205}
\begin{equation}
u(z,y)=y^{-r_+(z)}, \qquad 
r_+(z):=\frac{\frak{m}-\sqrt{\frak{m}^2+2\sigma^2 z}}{\sigma^2}.
\label{uGBM}
\end{equation}
This can be rewritten in exponential form as
$$
\pi(z,y)=u(z,y)=\exp\big\{p(y)\,[h(z)-1]\big\},
\qquad p(y):=-\log y,\quad h(z):=1+r_+(z).
$$
Since $r_+(0)=0$, we have $h(0)=1$, and $h$ admits the expansion
\eqref{uvexpexp}. Using a binomial expansion for $r_+(z)$, we have
\begin{equation}
h_{k} = -\frac{\frak{m}}{\sigma^2}\,k!\,
\binom{\tfrac12}{k}
\left(\frac{2\sigma^2}{\frak{m}^2}\right)^k =
(-1)^k (2k-3)!!\,\frac{\sigma^{2k-2}}{\frak{m}^{2k-1}},
\qquad k\ge 1,
\label{huGBM}
\end{equation}
with $(-1)!!:=1.$
By Corollary~\ref{cor2.6}, the cumulants associated with $u$ are
$$
c_k(T)
=(-1)^k\big(\log(S/x_0)\big)\,h_{k}
=(2k-3)!!\,\log(S/x_0)\,\frac{\sigma^{2k-2}}{\frak{m}^{2k-1}},
\qquad k\ge1.
$$
This result agrees with Eq.~(2.11) in \cite{di2023approximating} after rewriting
$\sigma^2$ and $\frak{m}$ in terms of the  parameters
$
a_{\mathrm{IG}}=\log^2(S/x_0)/\sigma^2$  and $b_{\mathrm{IG}}=\log(S/x_0)/\mathfrak{m}.
$

Now suppose $x_0>S$ and assume $\frak{m}<0.$ One can again represent $\tilde g(z)$ in the ratio form \eqref{ratio} with
$$
v(z,y)=y^{-r_-(z)}, \qquad 
r_-(z):=\frac{\frak{m}+\sqrt{\frak{m}^2+2\sigma^2 z}}{\sigma^2}.
$$
This can be rewritten as
$$
\pi(z,y)=v(z,y)=\exp\big\{p(y)\,[h(z)-1]\big\},\qquad p(y):=\log y,\quad h(z):=1-r_-(z).
$$
Since $r_-(0)=0$, the function $h$ admits an expansion as in \eqref{uvexpexp} with 
\begin{equation}
h_{k}= -\frac{|\frak{m}|}{\sigma^2}\,k!\,
\binom{\tfrac12}{k}
\left(\frac{2\sigma^2}{\frak{m}^2}\right)^k
=
(-1)^{k}(2k-3)!!\,\frac{\sigma^{2k-2}}{|\frak{m}|^{2k-1}},
\qquad k\geq 1.
\label{hvGBM}
\end{equation}
Corollary~\ref{cor2.6} yields
$$
c_k(T)=(-1)^k\log(x_0/S)\,h_{k}
=(2k-3)!!\;\log\!\left(\frac{x_0}{S}\right)\,
\frac{\sigma^{2k-2}}{|\frak{m}|^{2k-1}},
\qquad k\geq 1.
$$
%%%%%%%%%%%%%%%%%%%%%%%%%%%%%%%%%%%%%%%%%%
%%%%%%%%%%%%%%%%%%%%%%%%%%%%%%%%%%%%%%%%%
\subsection{The CIR process: downcrossing }
%---------------------------------------------
%----------------------------------------------------
Let us consider the CIR process $X(t)$, solution of the following SDE
$$
dX(t)=\kappa(\theta-X(t))\,dt+\sigma\sqrt{X(t)}\,dW(t),
\qquad X(0)=x_0.
$$
with $\kappa, \theta, \sigma > 0$. Let $S>0$ be a constant boundary. 
The boundary at the origin is entrance if  $\frac{2\kappa \theta}{\sigma^2}\geq 1$ and in this case the state space of $X(t)$ is $(0,\infty)$ \cite{forman2008}.
The process $X(t)$ is also commonly referred to as the Feller square-root process.
%-------------------------------------------------------
%\subsection{FPT through a constant boundary}
%-------------------------------------------------------
The Laplace transform of the upcrossing FPT pdf is \cite{MR4159245}
\begin{equation}
\tilde{g}(z) = 
\frac{
{}_1F_1\!\left(\dfrac{z}{\kappa};\dfrac{2\kappa\theta}{\sigma^2};\dfrac{2\kappa x_0}{\sigma^2}\right)
}{
{}_1F_1\!\left(\dfrac{z}{\kappa};\dfrac{2\kappa\theta}{\sigma^2};\dfrac{2\kappa S}{\sigma^2}\right)
}, \quad \hbox{for} \,\,\, x_0 < S 
\label{LTFelup}
\end{equation} 
where 
\begin{equation}{}_1F_1(s;c;y)=\sum_{n\ge0}\frac{\langle s\rangle_n}{\langle c\rangle_n}\frac{y^n}{n!} \quad c\notin\{0,-1,-2,\dots\}
\label{confl}
\end{equation}
is the confluent (Kummer) hypergeometric function and $\langle s\rangle_n=s(s+1)\cdots(s+n-1)$, $\langle s\rangle_0=1$, is the
Pochhammer symbol. Thus  
$\tilde{g}(z)$ in \eqref{LTFelup} has the form \eqref{ratio} with
\begin{equation}
u(z,y) = {}_1F_1\!\left(\dfrac{z}{\kappa};\chi \theta;\chi y\right) \,\, \hbox{\rm and} \,\,\,\, \chi=2\kappa/\sigma^2.
\label{uFel}
\end{equation}
In \cite{MR4159245}, an expansion in power series of $z$ of the confluent (Kummer)  hypergeometric function has been given
\begin{equation}
{}_1F_1\!\left(z;\,c;\,y\right)
=
1
+
\sum_{k\geq 1} z^k A_k(c,y) \,\,\,
\hbox{\rm with} \,\,\, 
A_k(c,y) = \left(
\sum_{n\geq k}
\begin{bmatrix} n \\ k \end{bmatrix}
\frac{y^{n}}{\langle c \rangle_n\,n!}
\right),
\label{1F1exp}
\end{equation}
where $\begin{bmatrix} n \\ j \end{bmatrix}$ are the unsigned Stirling numbers of the first kind. Therefore the expansion \eqref{uvexp} of the function $u$ has coefficients
\begin{equation}
\tilde{u}_j(y) = \frac{j!}{\kappa^j}
A_j(\chi \, \theta , \chi y) \quad j \geq 1.
\label{uiFel}
\end{equation}
Thus Theorem 1 in \cite{MR4159245} is a corollary of 
Proposition \ref{prop2.1}. For $x_0>S$ (downcrossing), considerably less is known about analytical expressions for the FPT density and its moments. The Laplace transform of the downcrossing FPT pdf is \cite{masoliver2012first} \begin{equation}
\tilde{g}(z) = 
\frac{
U\!\left(\dfrac{z}{\kappa};\, \dfrac{{2}  \kappa\theta}{\sigma^2};\, \dfrac{2\kappa x_0}{\sigma^2} \right)
}{
U\!\left(\dfrac{z}{\kappa};\, \dfrac{{2} \kappa\theta}{\sigma^2};\, \dfrac{2\kappa S}{\sigma^2} \right)
},  \quad \hbox{for} \,\,\, x_0 > S 
\label{LTFeldown}
\end{equation}
where $U$ denotes the confluent hypergeometric function of the second kind.
Thus $\tilde{g}(z)$ in \eqref{LTFeldown} has the form \eqref{ratio} with
\begin{equation}
v(z,y) = U\left(\dfrac{z}{\kappa}; \chi \theta; \chi y\right)
\label{vFel}
\end{equation}
with $\chi$ in \eqref{uFel}. A power series expansion in $z$ of the confluent hypergeometric function $U$ is given in the following theorem
when $\chi \theta \not \in \mathbb N.$ 
\begin{thm}
If $\chi \theta \not \in \mathbb N,$ then  $v$ in \eqref{vFel} admits the following power series expansion:
\begin{equation}
v(z,y) = 1 + \sum_{j\ge1} \mathcal D_j(\chi,\theta,y) \left(\frac{z}{\kappa}\right)^j,
\label{vexp}
\end{equation}
where
\begin{equation}
\mathcal D_j(\chi,\theta,y)
=
\Gamma(1-\chi\theta)\,\tilde D_j(\chi,\theta,y)
+
(\chi y)^{\,1-\chi\theta}\Gamma(\chi\theta-1)\,D_j^\star(\chi,\theta,y),
\qquad j\ge1,
\label{Dj_def}
\end{equation}
\begin{equation}
\tilde D_j(\chi,\theta,y)
=
\sum_{k=0}^{j}
A_k(\chi\theta,\chi y)\,
\beta_{j-k}(\chi,\theta),
\qquad j\ge0,
\label{Dtilde_new}
\end{equation}
where $A_0(\chi\theta,\chi y):=1$ and $\{A_j(\chi\theta,\chi y)\}_{j\ge1}$ are defined by
the expansion \eqref{1F1exp}, while 
\begin{equation}
\beta_j(\chi,\theta)
=
\frac{1}{j!\,\Gamma(1- \chi \theta)}\,
Y_j\!\Big(
-\psi(1- \chi \theta),\,
-\psi^{(1)}(1 - \chi \theta),\,
\dots,\,
-\psi^{(j-1)}(1- \chi \theta)
\Big),
\label{beta_bell}
\end{equation}
with $Y_j$ the complete (exponential) Bell polynomial, $\psi$ the digamma function, and $\psi^{(m)}$ the polygamma functions,
and
\begin{equation}
D^{\star}_j(\chi,\theta,y)
=
\sum_{k=1}^{j} \bar{a}_k\,C_{j-k}(\chi,\theta,y)
\label{Djstar_def}
\end{equation}
with 
\begin{equation}
C_j(\chi,\theta,y)
=
\begin{cases}
\displaystyle
1 + \sum_{k\ge1}(1-\chi\theta)^k\,A_k(2-\chi\theta,\chi y),
& j=0, \\
\displaystyle
\sum_{k\ge j}
\binom{k}{j}\,
(1 - \chi\theta)^{k-j}\,
A_k(2 - \chi\theta,\chi y),
& j\ge1
\end{cases}
\label{Cj_def1}
\end{equation}
and $\bar a_1=1$, $\bar a_2=\gamma$ (the Euler--Mascheroni constant),
\begin{equation}\label{ak}
(k-1)\bar a_k=\gamma\,\bar a_{k-1}+\sum_{j=1}^{k-2}(-1)^j\zeta(j+1)\,\bar a_{k-1-j},
\qquad k\ge3,
\end{equation}
with $\zeta$ the Riemann zeta function.
\end{thm}
\begin{proof}
The confluent hypergeometric function $U$ of the second kind in \eqref{vFel} can be represented in terms of the Kummer function as follows:
$$
U\!\left(\frac{z}{\kappa};\,\chi\theta;\,\chi y\right)
= \Gamma(1-\chi\theta) R_1 \bigg(\frac{z}{\kappa};\chi,\theta,y \bigg) + (\chi y)^{\,1-\chi\theta} \Gamma(\chi \theta-1)  R_2\bigg(\frac{z}{\kappa};\chi,\theta,y\bigg)
$$
where
\begin{equation}
R_1 \bigg(\frac{z}{\kappa};\chi,\theta,y\bigg) = 
\frac{\,{}_1F_1\!\left(\frac{z}{\kappa};\,\chi\theta;\,\chi y\right)}{\Gamma\!\left(\frac{z}{\kappa}+1-\chi\theta\right)}
\,\, \hbox{\rm and} \,\, 
R_2\bigg(\frac{z}{\kappa};\chi,\theta,y\bigg)= 
\frac{{}_1F_1\!\left(\frac{z}{\kappa}+1-\chi\theta;\,2-\chi\theta;\,\chi y\right)}{\Gamma\!\left(\frac{z}{\kappa}\right)}.
\label{H1H2}
\end{equation}
Note that, since $\chi \theta\notin\mathbb N$, $\Gamma(1-\chi\theta)$ and $\Gamma(\chi\theta-1)$ are finite.
From the expansion given in \cite{MR4159245} for the Kummer function, we have
\begin{equation}
{}_1F_1\!\left(\frac{z}{\kappa};\,\chi\theta;\,\chi y\right)
=
1+\sum_{j\ge1}\left(\frac{z}{\kappa}\right)^j A_j(\chi \theta,\chi y),
\,\, \hbox{\rm with} \,\, 
A_j(\chi \theta,\chi y)
=
\sum_{n\ge j}
\begin{bmatrix} n \\ j \end{bmatrix}
\frac{(\chi y)^n}{n!\,\langle \chi \theta \rangle_n}.
\label{numH1}
\end{equation}
Using the same expansion with shifted parameters, we write
$$
{}_1F_1\!\left(\frac{z}{\kappa}+1-\chi\theta;\,2-\chi\theta;\,\chi y\right)
=
1+\sum_{k\ge1}
\left(\frac{z}{\kappa}+1-\chi\theta\right)^k A_k(2-\chi\theta,\chi y).
$$
Expanding the binomial and collecting powers of $z$, we obtain
\begin{equation}
{}_1F_1\!\left(\frac{z}{\kappa}-\chi \theta+1;\,2-\chi\theta;\,\chi y\right)
= \sum_{j\ge 0} C_j(\chi,\theta,y)\left(\frac{z}{\kappa}\right)^j,
\label{numH2}
\end{equation}
with $C_j(\chi,\theta,y)$ given in \eqref{Cj_def1}. 
Since $1/\Gamma$ is an entire function, the map $z\mapsto \Gamma\big(\tfrac{z}{\kappa}+1-\chi\theta\big)^{-1}$ is analytic at $z=0$, with Taylor expansion
\begin{equation} \frac{1}{\Gamma\!\left(\dfrac{z}{\kappa}+1-\chi\theta\right)} = \sum_{j\ge0}\beta_j(\chi,\theta)\left(\frac{z}{\kappa}\right)^j \,\, \hbox{with} \,\, \beta_j(\chi,\theta):=\frac{1}{j!}\left.\frac{d^j}{dw^j}\Big(\Gamma(w)^{-1}\Big)\right|_{w=1- \chi \theta}. \label{denH1} \end{equation}

Moreover, set $w_0=1-\chi\theta$ and $t=z/\kappa$. Since $\Gamma(w_0+t)/\Gamma(w_0)$
equals $1$ at $t=0$, its logarithm is well defined for $t$ near $0$ and
$
\log[\Gamma(w_0+t)/\Gamma(w_0)]=\sum_{n\ge1}\psi^{(n-1)}(w_0)\,\frac{t^n}{n!},
$
so that
$\Gamma(w_0+t)^{-1}=\Gamma(w_0)^{-1}$ $\exp\big\{-\sum_{n\ge1}\psi^{(n-1)}(w_0)\,t^n/n!\big\}$. The identity \eqref{defCBp} then gives \eqref{beta_bell} for the coefficients $\beta_j(\chi,\theta)$.  Now, set $A_0(\chi\theta,\chi y)=1$ in \eqref{numH1}. By multiplying the functions in \eqref{numH1} and \eqref{denH1} by the Cauchy product, we recover the following expansion for $R_1:$
\begin{equation}
R_1 \bigg(\frac{z}{\kappa};\chi,\theta,y\bigg)=
\sum_{j\ge0} \tilde{D}_j(\chi,\theta,y)\,\frac{z^j}{\kappa^j} \quad \hbox{with} \quad
\tilde{D}_j(\chi,\theta,y)=\sum_{k=0}^{j} A_k(\chi \theta,\chi y)\,\beta_{j-k}(\chi,\theta).
\label{H1exp}
\end{equation}
Recall that $1/\Gamma(w)$ is entire and (5.7.1 in \cite{bessel})
\begin{equation}\label{invgamma_gen}
\frac{1}{\Gamma(w)}=\sum_{k\ge1}\bar a_k\,w^k,\qquad w\in\mathbb C,
\end{equation}
with $\{\bar a_k\}$ given in \eqref{ak}.
By multiplying the expansion \eqref{numH2} by \eqref{invgamma_gen} with $w=z/\kappa$, we recover the following
expansion for $R_2$:
\begin{equation}
R_2\bigg(\frac{z}{\kappa};\chi,\theta,y\bigg)
=\sum_{j\ge 1 }D^{\star}_j(\chi,\theta,y) \bigg( \frac{z}{\kappa}\bigg)^j
\quad \hbox{with} \quad 
D^{\star}_j(\chi,\theta,y)=\sum_{k=1}^{j} \bar{a}_k\,C_{j-k}(\chi,\theta,y).  
\label{H2exp}
\end{equation}
Therefore the function $U$ in \eqref{LTFeldown} has the following expansion: 
$$
U\!\left(\frac{z}{\kappa};\,\chi\theta;\,\chi y\right)
= \sum_{j\ge0} \mathcal D_j(\chi,\theta,y)\left(\frac{z}{\kappa}\right)^j,
$$
with ${\mathcal D}_0(\chi,\theta,y) = \Gamma(1-\chi\theta)\,\tilde D_0(\chi,\theta,y)$
and $\mathcal D_j(\chi,\theta,y)$ given in \eqref{Dj_def}  for $j\ge1.$ Now observe that $\tilde D_0(\chi,\theta,y) = \beta_0(\chi,\theta) = 1/\Gamma(1-\chi\theta)$ therefore
${\mathcal D}_0(\chi,\theta,y) = 1.$
\end{proof}

%------------------------------------------------------------
\section{Two-boundary FET moments and cumulants}
%------------------------------------------------------------
Given the continuous Markov process $X(t)$ with $X(0)=x_0 \in (a,b)$ define the FET rv $T_{ab}$ through the two boundaries $a$ and $b$  as
$$
T_{ab}
:= \inf\{\, t \ge 0 \;:\; X(t)\le a \ \text{or}\ X(t)\ge b \,\}.$$
Denote by $g_{ab}(t)$ the pdf of $T_{ab}$
and by $\tilde g(z)$ its Laplace transform whose
 expression is \cite{darling1953first}
\begin{equation}
\tilde g(z) = \mathbb E[e^{-zT_{ab}}]
=
\frac{
v(z,x_0)\bigl[u(z,a)-u(z,b)\bigr]
-
u(z,x_0)\bigl[v(z,a)-v(z,b)\bigr]
}{
u(z,a)v(z,b)-u(z,b)v(z,a)
},
\label{LT2barriere}
\end{equation}
with $u$ and $v$ functions given in \eqref{ratio1}. In the following, we assume $\tilde u_1(a)-\tilde u_1(b)
-
\tilde v_1(a)+\tilde v_1(b) \neq 0.$ 
%---------------------------------------------
%\subsection{Computing the FET moments and cumulants}
%---------------------------------------------

The following theorem provides explicit analytical expressions for the moments of arbitrary order $k$ of the FET rv.
\begin{thm}
\label{thm2.10}
If the functions $u$ and $v$ in \eqref{LT2barriere}
admit the egf expansions \eqref{expgf} with $ u(0,y)=v(0,y)=1$ and coefficients $\{\tilde{u}_k(y) \}, \{\tilde{v}_k(y) \}$ respectively, then
\begin{equation}
{\mathbb E}[T_{ab}^k]
=
(-1)^k
\sum_{m=0}^k
\binom{k}{m}
\frac{g_{1,m+1}(x_0,a,b)}{m+1}
Q_{k-m}, \qquad (k \geq 1)
\label{formachiusa}
\end{equation}
where $Q_0=1/g_{2,1},$
\begin{equation}
Q_n
=
\sum_{r=0}^n
\frac{(-1)^r r!}{[g_{2,1}(a,b)]^{r+1}}
B_{n,r}
\left(
\frac{g_{2,2}(a,b)}{2},
\ldots,
\frac{g_{2,n-r+2}(a,b)}{n-r+2}
\right), \qquad (n \geq 1)
\label{Qn_def}
\end{equation}
and $\{B_{n,r}\}$ denote the exponential Bell polynomials \eqref{def_expBp}. The coefficients $\{g_{1,m}\}_{m \geq 1}$ and $\{g_{2,m}\}_{m \geq 1}$ are given by
\begin{equation}
g_{1,m}(x_0,a,b)
=
\sum_{i=0}^{m}
\binom{m}{i}
\Big(
\tilde v_i(x_0)\,[\tilde u_{m-i}(a)-\tilde u_{m-i}(b)]
-
\tilde u_i(x_0)\,[\tilde v_{m-i}(a)-\tilde v_{m-i}(b)]
\Big),
\label{g1_def}
\end{equation}
and
\begin{equation}
g_{2,m}(a,b)
=
\sum_{i=0}^{m}
\binom{m}{i}
\big[
\tilde u_i(a)\tilde v_{m-i}(b)
-
\tilde u_i(b)\tilde v_{m-i}(a)
\big].
\label{g2_def}
\end{equation}
\end{thm}
\begin{proof}
In \eqref{LT2barriere}, set
\begin{equation}
\begin{aligned}
G_1(z)
&: =
v(z,x_0)\bigl[u(z,a)-u(z,b)\bigr]
-
u(z,x_0)\bigl[v(z,a)-v(z,b)\bigr],\\
G_2(z)
&: =
u(z,a)v(z,b)
-
u(z,b)v(z,a).
\end{aligned}
\label{G1G2}
\end{equation}

Since the functions $u$ and $v$ 
admit egf expansions \eqref{expgf},
both $G_1$ and $G_2$ admit power series representations
\begin{equation}
G_1(z)=\sum_{m\ge1} g_{1,m}(x_0,a,b)\frac{z^m}{m!},
\qquad
G_2(z)=\sum_{m\ge1} g_{2,m}(a,b)\frac{z^m}{m!},
\label{G1G2exp}
\end{equation}
with $G_1(0)=G_2(0)=0$.
The coefficients $g_{2,m}(a,b)$ follow from the Cauchy product \eqref{Cauchyproductegf}:
\begin{align*}
u(z,a)\,v(z,b)
&=
\sum_{m\ge0}
\left(
\sum_{k=0}^m
\binom{m}{k}
\,\tilde u_k(a)\,\tilde v_{m-k}(b)
\right)
\frac{z^m}{m!},\\
u(z,b)\,v(z,a)
&=
\sum_{m\ge0}
\left(
\sum_{k=0}^m
\binom{m}{k}
\,\tilde u_k(b)\,\tilde v_{m-k}(a)
\right)
\frac{z^m}{m!},
\end{align*}
which gives \eqref{g2_def}.
Similarly, \eqref{g1_def} follows from
\begin{align*}
v(z,x_0)\bigl[u(z,a)-u(z,b)\bigr]
&=
\sum_{m\ge0}
\left[
\sum_{k=0}^m
\binom{m}{k}
\,\tilde v_k(x_0)\,
\bigl(\tilde u_{m-k}(a)-\tilde u_{m-k}(b)\bigr)
\right]
\frac{z^m}{m!},\\
u(z,x_0)\bigl[v(z,a)-v(z,b)\bigr]
&=
\sum_{m\ge0}
\left[
\sum_{k=0}^m
\binom{m}{k}
\,\tilde u_k(x_0)\,
\bigl(\tilde v_{m-k}(a)-\tilde v_{m-k}(b)\bigr)
\right]
\frac{z^m}{m!}.
\end{align*}
Since both series vanish at the origin, define
\begin{equation}\label{eq:Hdef}
H_1(z):=\frac{G_1(z)}{z},\qquad H_2(z):=\frac{G_2(z)}{z}.
\end{equation}
Then
\begin{equation}
\tilde g(z)=\frac{G_1(z)}{G_2(z)}=\frac{H_1(z)}{H_2(z)},
\label{newratio}
\end{equation}
with
\begin{equation}
H_1(z)
=
\sum_{m\ge0}
\frac{g_{1,m+1}(x_0,a,b)}{m+1}
\frac{z^m}{m!},
\qquad
H_2(z)
=
\sum_{m\ge0}
\frac{g_{2,m+1}(a,b)}{m+1}
\frac{z^m}{m!}.
\label{H1H2def}
\end{equation}

Since $g_{2,1}(a,b)
=
\tilde u_1(a)-\tilde u_1(b)
-
\tilde v_1(a)+\tilde v_1(b)\neq 0$, $H_2(z)$ has multiplicative inverse 
$$
\frac{1}{H_2(z)}
=
\sum_{n\ge0} Q_n \frac{z^n}{n!},
$$
where
$$
Q_n
=
\sum_{r=0}^n
\frac{(-1)^r r!}{[g_{2,1}(a,b)]^{r+1}}
B_{n,r}
\left(
\frac{g_{2,2}(a,b)}{2},
\ldots,
\frac{g_{2,n-r+2}(a,b)}{n-r+2}
\right).
$$

Hence
$$
\tilde g(z)
=
\left(
\sum_{m\ge0}
\frac{g_{1,m+1}(x_0,a,b)}{m+1}
\frac{z^m}{m!}
\right)
\left(
\sum_{n\ge0} Q_n \frac{z^n}{n!}
\right).
$$

Applying again the Cauchy product \eqref{Cauchyproductegf} yields
$$
\tilde g(z)
=
\sum_{k\ge0}
\left[
\sum_{m=0}^k
\binom{k}{m}
\frac{g_{1,m+1}(x_0,a,b)}{m+1}
Q_{k-m}
\right]
\frac{z^k}{k!}.
$$
The result follows from \eqref{mom1}.
\end{proof}
Building upon this result, we can also derive the following recursive expression for the FET moments.
\begin{cor}
\label{2.9}
Under the hypotheses of Theorem \ref{thm2.10}, the FET moments $\mathbb{E}[T^k_{ab}]$ for $k \geq 1$ are given in
\eqref{mom1} where $\{\tilde g_k\}$   are defined recursively by
\begin{equation}
\tilde g_k=\frac{1}{(k+1)\,g_{2,1}(a,b)}\Bigg(g_{1,k+1}(x_0,a,b)-g_{2,k+1}(a,b)
-\sum_{j=1}^{k-1}\binom{k+1}{j+1}g_{2,j+1}(a,b)\,\tilde g_{k-j}\Bigg),
\label{momT2}
\end{equation}
with $\{g_{1,m}(x_0,a,b)\}$ and $\{g_{2,m}(a,b)\}$ given by
\eqref{g1_def} and \eqref{g2_def}, respectively.
\end{cor}
\begin{proof}
Since $G_1(0)=G_2(0)=0,$ where $G_1$ and $G_2$ are defined in \eqref{G1G2}, 
we divide both sides of  the identity $G_2(z)\tilde g(z)=G_1(z)$ by $z$.  
Then, we have $H_2(z)\tilde g(z)=H_1(z)$
with $H_1$ and $H_2$ given in \eqref{H1H2def}, that is
$$
\left(
\sum_{m\ge0}
\frac{g_{2,m+1}(a,b)}{m+1}\frac{z^m}{m!}
\right)
\left(
1+\sum_{m\ge1}\tilde g_m\frac{z^m}{m!}
\right)
=
\sum_{m\ge0}
\frac{g_{1,m+1}(x_0,a,b)}{m+1}\frac{z^m}{m!}.
$$
By the Cauchy product rule \eqref{Cauchyproductegf}, we have
\begin{equation}
\sum_{j=0}^{k}
\binom{k}{j}
\frac{g_{2,j+1}(a,b)}{j+1}
\tilde g_{k-j}
=
\frac{g_{1,k+1}(x_0,a,b)}{k+1}, \qquad 
(k\ge0).
\label{ricorsione}
\end{equation}
For $k=0$, \eqref{ricorsione} gives the compatibility identity
$g_{2,1}(a,b)=g_{1,1}(x_0,a,b)
=
\tilde u_1(a)-\tilde u_1(b)
-
\tilde v_1(a)+\tilde v_1(b)$, that is not zero by assumption. For $k\ge1$, isolating the term with $j=0$ in \eqref{ricorsione} gives
$$
g_{2,1}(a,b)\tilde g_k
+
\sum_{j=1}^{k}
\binom{k}{j}
\frac{g_{2,j+1}(a,b)}{j+1}
\tilde g_{k-j}
=
\frac{g_{1,k+1}(x_0,a,b)}{k+1}
$$
from which,
$$
\tilde g_k
=
\frac{1}{g_{2,1}(a,b)}
\left(
\frac{g_{1,k+1}(x_0,a,b)}{k+1}
-
\frac{g_{2,k+1}(a,b)}{k+1}
-
\sum_{j=1}^{k-1}
\binom{k}{j}
\frac{g_{2,j+1}(a,b)}{j+1}
\tilde g_{k-j}
\right).
$$
Since
$
\frac{1}{j+1}\binom{k}{j}=\frac{1}{k+1}\binom{k+1}{j+1},
$
factoring out $1/(k+1)$ gives \eqref{momT2} and the result follows taking into account \eqref{mom1}.
\end{proof}
\begin{cor}
\label{Cor2.10}
If $
u(z,y)=\exp\{p(y)[h_u(z)-1]\}$  and $v(z,y)=\exp\{q(y)[h_v(z)-1]\},$
where $h_u(0)=h_v(0)=1$ and $h_u(z)$, $h_v(z)$ admit expansions as egf \eqref{expgf} with coefficients $\{h_{u,r}\}$ and $\{h_{v,r}\}$ respectively, then
\eqref{formachiusa} and \eqref{momT2} still hold with
$$
g_{1,m}(x_0,a,b)
=
\mathcal Y_m(p(a),q(x_0))
-
\mathcal Y_m(p(b),q(x_0))
-
\mathcal Y_m(p(x_0),q(a))
+
\mathcal Y_m(p(x_0),q(b)),
$$
and
$
g_{2,m}(a,b)
=
\mathcal Y_m(p(a),q(b))
-
\mathcal Y_m(p(b),q(a))
$
where 
\begin{equation}
\mathcal Y_m(\alpha,\beta)
:=
Y_m\bigl(
\alpha h_{u,1}+\beta h_{v,1},
\ldots,
\alpha h_{u,m}+\beta h_{v,m}
\bigr), \alpha,\beta\in\mathbb R
\label{Ym}
\end{equation}
and $Y_m$ is the $m$-th complete Bell polynomial \eqref{cBp}. 
\end{cor}
\begin{proof}
Since
$$
p(y)[h_u(z)-1]+q(w)[h_v(z)-1]
=
\sum_{r\ge1}
\bigl(p(y)h_{u,r}+q(w)h_{v,r}\bigr)
\frac{z^r}{r!},
$$
from \eqref{defCBp} we have
\begin{equation}
u(z,y)v(z,w)
=
\exp\{p(y)[h_u(z)-1]+q(w)[h_v(z)-1]\} = \sum_{m\ge0}
\mathcal Y_m(p(y),q(w))\frac{z^m}{m!},
\label{expformula}
\end{equation}
where $\{\mathcal Y_m\}$ are given in \eqref{Ym}. Therefore
$$
\begin{aligned}
v(z,x_0)u(z,a) &= \sum_{m\ge0}\mathcal Y_m(p(a),q(x_0))\frac{z^m}{m!}, \,\,\,
v(z,x_0)u(z,b) = \sum_{m\ge0}\mathcal Y_m(p(b),q(x_0))\frac{z^m}{m!}, \\
u(z,x_0)v(z,a) &= \sum_{m\ge0}\mathcal Y_m(p(x_0),q(a))\frac{z^m}{m!}, \,\,\,
u(z,x_0)v(z,b) = \sum_{m\ge0}\mathcal Y_m(p(x_0),q(b))\frac{z^m}{m!}.
\end{aligned}
$$
Substituting these expansions into $G_1(z)$ in \eqref{G1G2} gives the
claimed formula for $g_{1,m}$. The formula for $g_{2,m}$ follows similarly, substituting
$$
u(z,a)v(z,b)
=
\sum_{m\ge0}
\mathcal Y_m(p(a),q(b))\frac{z^m}{m!},
 \,\,\,\,
u(z,b)v(z,a)
=
\sum_{m\ge0}
\mathcal Y_m(p(b),q(a))\frac{z^m}{m!}
$$
into $G_2(z)$ given in \eqref{G1G2} 
\end{proof}
This approach also yields explicit analytical expressions for the cumulants of the FET rv of arbitrary order $k$.
\begin{cor} \label{cor5.4}
Under the hypotheses of Theorem \ref{thm2.10}, the cumulants of the FET rv $T_{ab}$ are
\begin{equation}
c_k(T_{ab})
=
(-1)^k\big[
P_k(h_{1,0},h_{1,1},\ldots,h_{1,k}) - P_k(h_{2,0},h_{2,1},\ldots,h_{2,k}) \big]
\label{cumab}
\end{equation}
where
$P_k$ is the $k$-th logarithmic  polynomial \eqref{lppegf}, 
\begin{equation}
h_{1,m}=\frac{g_{1,m+1}(x_0,a,b)}{m+1} \quad \hbox{and} \quad h_{2,m}=\frac{g_{2,m+1}(a,b)}{m+1}, \quad (m \geq 0)
\label{h1mh2m}
\end{equation}
with 
$\{g_{1,k}(x_0,a,b)\}$ and $\{g_{2,k}(a,b)\}$ given in \eqref{g1_def} and \eqref{g2_def}, respectively. 
\end{cor}
\begin{proof}
From \eqref{newratio}, we have $\tilde g(z)=H_1(z)/H_2(z)$,
where $H_i(z)$, $i=1,2$, have coefficients \eqref{h1mh2m}
in the expansions \eqref{H1H2def}.
Since $
H_1(0)=h_{1,0}=g_{1,1}(x_0,a,b)
      =h_{2,0}=g_{2,1}(a,b)=H_2(0)\ne0,
$
we can write
\begin{equation}
\log\tilde g(z)
=
\log\frac{H_1(z)}{H_1(0)}
-
\log\frac{H_2(z)}{H_2(0)}.
\label{logg}
\end{equation}
By the definition of the logarithmic polynomials \eqref{lppegf} and \eqref{lognorm},
\[
\log\frac{H_i(z)}{H_i(0)}
=
\sum_{k\ge1}
P_k(h_{i,0},h_{i,1},\ldots,h_{i,k})
\frac{z^k}{k!}, \qquad i=1,2.
\]
Comparing coefficients of $z^k/k!$ and using \eqref{cgf} and \eqref{cummomter}, we obtain
\eqref{cumab}.
\end{proof}
Under the assumptions of Corollary \ref{Cor2.10}, the cumulants of $T_{ab}$ are given by
\eqref{cumab} with $\{g_{1,k}(x_0,a,b)\}$
and $\{g_{2,k}(a,b)\}$ given in Corollary
\ref{Cor2.10}.

\begin{thm}
\label{2.13}
If the functions $u$ and $v$ in \eqref{LT2barriere}
admit the ogf expansions \eqref{ordgf} with  $ u(0,y)=v(0,y)=1$ and coefficients $\{\tilde{u}_k(y) \}, \{\tilde{v}_k(y) \}$, respectively,  then  
\begin{equation}
\mathbb E[T_{ab}^k]
=
(-1)^k k!
\sum_{m=0}^k
g_{1,m+1}(x_0,a,b)\,Q_{k-m}, \qquad (k \geq 1)
\label{formachiusa_ord}
\end{equation}
where
\begin{equation}
Q_n
=
\frac{1}{g_{2,1}(a,b)}
\sum_{r=0}^{n}
\left(
-\frac{1}{g_{2,1}(a,b)}
\right)^r
 B^{(o)}_{n,r}
\bigl(
g_{2,2}(a,b),
\ldots,
g_{2,n-r+2}(a,b)
\bigr),
\label{Qn_def_ord}
\end{equation}
and $\{B^{(o)}_{n,r}\}$ denote the ordinary Bell polynomials \eqref{def_ordBp}. The coefficients $\{g_{1,m}\}_{m \geq 1}$ and $\{g_{2,m}\}_{m \geq 1}$ are given by
\begin{equation}
g_{1,m}(x_0,a,b)
=
\sum_{i=0}^{m}
\Big(
\tilde v_i(x_0)\,[\tilde u_{m-i}(a)-\tilde u_{m-i}(b)]
-
\tilde u_i(x_0)\,[\tilde v_{m-i}(a)-\tilde v_{m-i}(b)]
\Big),
\label{g1_def_ord}
\end{equation}
and
\begin{equation}
g_{2,m}(a,b)
=
\sum_{i=0}^{m}
\big[
\tilde u_i(a)\tilde v_{m-i}(b)
-
\tilde u_i(b)\tilde v_{m-i}(a)
\big].
\label{g2_def_ord}
\end{equation}
\end{thm}
\begin{proof}
Consider the functions $G_1(z)$ and $G_2(z)$ given in \eqref{G1G2}. Since the functions $u$ and $v$ admit ogf expansions \eqref{ordgf},  
both $G_1$ and $G_2$ have ogf expansions \eqref{ordgf} 
\begin{equation}
G_1(z)=\sum_{m\ge1}g_{1,m}(x_0,a,b)z^m,
\qquad
G_2(z)=\sum_{m\ge1}g_{2,m}(a,b)z^m,
\label{G1G2exp_ord}
\end{equation}
since $G_1(0)=G_2(0)=0$.
Since $G_2(z)$ is the difference of the two products
$u(z,a)v(z,b)$ and $u(z,b)v(z,a)$, applying the Cauchy product
formula \eqref{Cauchyproductogf} to each product and subtracting
the resulting coefficients gives \eqref{g2_def_ord}.
The same argument applied to $G_1(z)$ gives \eqref{g1_def_ord}. 
Then consider again the functions $H_1(z)$ and $H_2(z)$ defined in \eqref{eq:Hdef},
with $G_1(z)$ and $G_2(z)$ in  \eqref{G1G2exp_ord}.  Again 
\eqref{newratio} holds, now with 
\begin{equation}
H_1(z)
=
\sum_{m\ge0}g_{1,m+1}(x_0,a,b)z^m,
\qquad
H_2(z)
=
\sum_{m\ge0}g_{2,m+1}(a,b)z^m.
\label{H1H2ord}
\end{equation}
Since $g_{2,1}(a,b)\neq 0$, the series $H_2(z)$ is invertible and such that
$$
\frac{1}{H_2(z)}
=
\frac{1}{g_{2,1}(a,b)}
\sum_{r\ge0}
\left(
-\frac{1}{g_{2,1}(a,b)}
\sum_{j\ge1}g_{2,j+1}(a,b)z^j
\right)^r.
$$
Using \eqref{pow_ord}, we obtain $
1/H_2(z) =
\sum_{n\ge0}Q_n z^n,
$
with $Q_n$ given in \eqref{Qn_def_ord}.
Hence
$$
\tilde g(z)
=
\left(
\sum_{m\ge0}
g_{1,m+1}(x_0,a,b)z^m
\right)
\left(
\sum_{n\ge0}Q_n z^n
\right) = \sum_{k\ge0}
\left[
\sum_{m=0}^{k}
g_{1,m+1}(x_0,a,b)Q_{k-m}
\right]z^k
$$
by the Cauchy product \eqref{Cauchyproductogf}. 
The result follows from \eqref{mom1}. 
\end{proof}
The following two corollaries provide, respectively, a recursive formula for the moments and an explicit analytical expression for the cumulants of the FET rv.
\begin{cor}
Under the hypotheses of Theorem \ref{2.13} 
the FET moments $\mathbb{E}[T^k_{ab}]$ for $k \geq 1$ are given in
\eqref{mom1} where $\{\tilde g_k\}$   are defined recursively by
\begin{equation}
\tilde{g}_k
=
\frac{k!}{g_{2,1}(a,b)}\left[
g_{1,k+1}{(x_0,a,b)}
- g_{2,k+1}(a,b)
- \sum_{j=1}^{k-1} g_{2,j+1}(a,b)\frac{\tilde{g}_{k-j}}{(k-j)!}
\right],
\label{momT2ord}
\end{equation}
with $\{g_{1,k}(x_0,a,b)\}$ and $\{g_{2,k}(a,b)\}$ given by
\eqref{g1_def_ord} and \eqref{g2_def_ord}, respectively.
\end{cor}
\begin{proof}
Consider $H_2(z)\tilde g(z)=H_1(z)$ with $H_1(z)$ and $H_2(z)$ given in \eqref{H1H2ord}. Then we have 
\begin{equation}
\left(\sum_{m \ge 0} m ! g_{2,m+1}(a,b) \frac{z^m}{m!} \right)
\left(1 + \sum_{j \ge 1} \tilde{g}_j \frac{z^j}{j!} \right)
=  \sum_{m \ge 0} m! g_{1,m+1}{(x_0,a,b)} \frac{z^m}{m!}.
\label{neweq}
\end{equation}
By the Cauchy product rule \eqref{Cauchyproductegf}, we recover
$
g_{1,k+1}{(x_0,a,b)}
=
\sum_{j=0}^k g_{2,j+1}(a,b) \tilde{g}_{k-j}/(k-j)!.$
By isolating the term corresponding to $j=0$ and $j=k$ we have 
$$
g_{2,1}(a,b) \frac{\tilde{g}_k}{k!}
=
g_{1,k+1}{(x_0,a,b)}
- g_{2,k+1}(a,b)
- \sum_{j=1}^{k-1} g_{2,j+1}(a,b)\frac{\tilde{g}_{k-j}}{(k-j)!}
$$
from which the result follows. 
\end{proof}
\begin{cor}
\label{2.14}
Under the hypotheses of Theorem \ref{2.13},  the cumulants of $T_{ab}$ are 
\begin{equation}
c_k(T_{ab})=(-1)^k k! \left( P_k^{(o)}
\bigl(
\tilde{h}_{1,0},
\ldots,
\tilde{h}_{1,k}
\bigr)
-
P_k^{(o)}
\bigl(
\tilde{h}_{2,0},
\ldots,
\tilde{h}_{2,k}
\bigr)\right),
\label{cumulants_ord}
\end{equation}
where
$P^{(o)}_k$ is the $k$-th ordinary logarithmic polynomial \eqref{lppogf}, 
\begin{equation}
\tilde{h}_{1,m}=g_{1,m+1}(x_0,a,b) \quad \hbox{and} \quad \tilde{h}_{2,m}=g_{2,m+1}(a,b), \quad (m \geq 0)
\label{h1mh2m_ord}
\end{equation}
with 
$\{g_{1,k}(x_0,a,b)\}$ and $\{g_{2,k}(a,b)\}$ given in \eqref{g1_def_ord} and \eqref{g2_def_ord}, respectively.
\end{cor}
\begin{proof}
From \eqref{newratio}, we have $\tilde g(z)=H_1(z)/H_2(z)$,
where $H_i(z)$, $i=1,2$, have coefficients \eqref{h1mh2m_ord}
in the expansions \eqref{H1H2ord}.
Since $
H_1(0)=\tilde h_{1,0}=g_{1,1}(x_0,a,b)
      =\tilde h_{2,0}=g_{2,1}(a,b)=H_2(0)\ne0,$
we can write $\log\tilde g(z)$ as in \eqref{logg}.
By the definition of the ordinary logarithmic polynomials
\eqref{lppogf} and \eqref{lognorm},
$$
\log\frac{H_i(z)}{H_i(0)}
=
\sum_{k\ge1}
P_k^{(o)}(\tilde h_{i,0},\tilde h_{i,1},\ldots,\tilde h_{i,k})
z^k, \qquad i=1,2.
$$
Comparing coefficients of
$z^k$ with \eqref{cgf} gives
$\tilde c_k=k!\big[P^{(o)}_k(\tilde h_{1,0},\dots,\tilde h_{1,k})
-P^{(o)}_k(\tilde h_{2,0},\dots,\tilde h_{2,k})\big]$, and \eqref{cumulants_ord}
follows from \eqref{cummomter}. 
\end{proof}

\subsection{Geometric Brownian motion}
For a GBM, a negative lower boundary $a<0$ is not attainable, since the state space is 
$(0,\infty)$. If \(a\le0<x_0<b\), the exit time reduces to the one-sided FPT through \(b\), studied in Section 3.1. We therefore consider \(0<a<x_0<b\). For $\frak{m}\ne 0$, the denominator $G_2$
in \eqref{LT2barriere} has a nonzero constant term, as shown below. We compute the
FET moments by expanding the products $u(z,y)v(z,w)$ in \eqref{G1G2}
and comparing coefficients in $G_2(z)\tilde g(z)=G_1(z)$.
We have 
$$u(z,y)=y^{-r_+(z)}, \quad v(z,y)=y^{-r_-(z)}, \quad r_{\pm}(z)=\frac{\frak{m}\mp\sqrt{\frak{m}^2+2\sigma^2 z}}{\sigma^2}$$
with
$$
r_+(0)=0,\ r_-(0)=\lambda \ \text{if } \frak{m}>0,
\quad
r_-(0)=0,\ r_+(0)=-\lambda \ \text{if } \frak{m}<0,
\quad
\lambda:=\frac{2|\frak{m}|}{\sigma^2}.
$$
Depending on the sign of $\frak{m}$, only one of the functions $u(z,y)$ and $v(z,y)$ is normalized at $z=0$. Consequently, they cannot both be simultaneously expressed in the exponential form of Corollary~\ref{Cor2.10}. Suppose $\frak{m}>0$. Since  $r_{-}(z) + r_{+}(z)=\lambda$ then  
$$v(z,y)
=
y^{-\lambda}\exp\big\{\log(y)[h_v(z)-1]\big\},
\quad \hbox{with} \quad
h_v(z)=1+r_{+}(z),
$$
while $u(z,y)$ is given by \eqref{uGBM}. 
Therefore $h_v(z)$   admits an expansion as egf with coefficients
$$h_{v,k} = h_k =  
(-1)^{k} (2k-3)!!\,\frac{\sigma^{2k-2}}{\frak{m}^{2k-1}}, \quad k \geq 1$$
from \eqref{huGBM} and also $h_{u,k}=h_k.$ Moreover,
\begin{eqnarray*}
u(z,y)v(z,w) & = & y^{-r_+(z)}w^{-r_-(z)}=y^{-r_+(z)}w^{-\lambda+r_+(z)} =
w^{-\lambda}\left(\frac{w}{y}\right)^{r_+(z)} \\
& = &  w^{-\lambda}\exp\left\{r_+(z)\log\frac{w}{y}\right\} = w^{-\lambda}
\sum_{m\ge0}
Y_m\!\left(
h_{1}\log\frac{w}{y},
\ldots,
h_{m}\log\frac{w}{y}
\right)
\frac{z^m}{m!}
\end{eqnarray*}
from \eqref{defCBp}. Substituting these expansions into \eqref{G1G2}, we obtain
$G_i(z)=\sum_{m\ge0} g_{i,m}\,z^m/m!$, $i=1,2$, with
$$
\begin{aligned}
g_{2,m}(a,b)
={}&
b^{-\lambda}
Y_m\!\left(h_1\log\frac{b}{a},\ldots,h_m\log\frac{b}{a}\right)
-
a^{-\lambda}
Y_m\!\left(h_1\log\frac{a}{b},\ldots,h_m\log\frac{a}{b}\right),
\\
g_{1,m}(x_0,a,b)
={}&
x_0^{-\lambda}
\Big[
Y_m\!\left(h_1\log\frac{x_0}{a},\ldots,h_m\log\frac{x_0}{a}\right)
-
Y_m\!\left(h_1\log\frac{x_0}{b},\ldots,h_m\log\frac{x_0}{b}\right)
\Big]
\\
&-
a^{-\lambda}
Y_m\!\left(h_1\log\frac{a}{x_0},\ldots,h_m\log\frac{a}{x_0}\right)
+
b^{-\lambda}
Y_m\!\left(h_1\log\frac{b}{x_0},\ldots,h_m\log\frac{b}{x_0}\right).
\end{aligned}
$$
Note that, unlike \eqref{G1G2exp}, here the expansions of $G_1$ and $G_2$
start at $m=0$, since $v(0,y)=y^{-\lambda}\neq 1$; hence we work with $G_2(z)\tilde{g}(z) = G_1(z)$ without dividing by $z.$ Since $g_{1,0}(x_0,a,b)=g_{2,0}(a,b)=b^{-\lambda}-a^{-\lambda}\neq 0$, we recover $\tilde g_0=1$ and
\begin{equation}\label{eq:recGBM}
\tilde g_k=\frac{1}{g_{2,0}(a,b)}
\left(
g_{1,k}(x_0,a,b)-\sum_{j=1}^{k}\binom{k}{j}g_{2,j}(a,b)\,\tilde g_{k-j}
\right),\qquad k\ge1.
\end{equation}
The same recursion applies when \(\frak{m}<0\), with \(g_{2,0}(a,b)=a^\lambda-b^\lambda \ne 0\) and the following coefficients 
$$
\begin{aligned}
g_{2,m}(a,b)
={}&
a^{\lambda}
Y_m\!\left(h_1\log\frac{a}{b},\ldots,h_m\log\frac{a}{b}\right)
-
b^{\lambda}
Y_m\!\left(h_1\log\frac{b}{a},\ldots,h_m\log\frac{b}{a}\right),
\\
g_{1,m}(x_0,a,b)
={}&
a^{\lambda}
Y_m\!\left(h_1\log\frac{a}{x_0},\ldots,h_m\log\frac{a}{x_0}\right)
-
b^{\lambda}
Y_m\!\left(h_1\log\frac{b}{x_0},\ldots,h_m\log\frac{b}{x_0}\right)
\\
&-
x_0^{\lambda}
\Big[
Y_m\!\left(h_1\log\frac{x_0}{a},\ldots,h_m\log\frac{x_0}{a}\right)
-
Y_m\!\left(h_1\log\frac{x_0}{b},\ldots,h_m\log\frac{x_0}{b}\right)
\Big]
\end{aligned}
$$
where $h_k=(-1)^{k+1}(2k-3)!! \sigma^{2k-2}/|\frak{m}|^{2k-1}.$ The FET moments and FET cumulants follow  from \eqref{mom1} and  \eqref{cummomter} respectively.
%%%%%%%%%%%%%%%%%%%%%%%%%%%%%%%%%%%%%
\section{\label{sec:level2}
Application: the Ornstein-Uhlenbeck process}
%%%%%%%%%%%%%%%%%%%%%%%%%%%%%%%%%%%%%
Let us consider the OU process $X(t)$, solution of the following SDE
\begin{equation}
{\rm d} X(t)=\left( - \frac{1}{\theta} X(t) + \eta \right) {\rm d}t + \sigma {\rm d} W(t), \quad X(0)=x_0
\label{OU}
\end{equation}
with $\sigma, \theta > 0,$ and $\eta \in {\mathbb R}$. Let $S$ be a constant boundary. The transition pdf $f(x,t\mid y,\tau)$ of $X(t)$ is Gaussian and reads, for $\tau < t$,
$$ \mathcal{N}\bigg(y e^{- (t-\tau)/\theta}+\eta \theta(1-e^{-(t-\tau)/\theta}), \frac{\sigma^2 \theta}{2} \left( 1 - e^{-2 (t-\tau)/\theta} \right) \bigg).$$
It is obtained as the solution of the Fokker–Planck equation
\begin{equation}
\frac{\partial}{\partial t} f(x,t \mid y,\tau)
= - \frac{\partial}{\partial x} \left[ \left( -\frac{x}{\theta} + \eta \right) f(x,t \mid y,\tau) \right]
+ \frac{\sigma^{2}}{2} \, \frac{\partial^{2}}{\partial x^{2}} f(x,t \mid y,\tau),
\label{1}
\end{equation}
with initial condition
$
f(x,t \mid y,t) = \delta(x-y).
$
The stationary solution of \eqref{1}, as $t-\tau \rightarrow \infty$, is ${\mathcal N}\big(\eta \theta, \frac{\theta \sigma^2}{2}\big).$ The Laplace transform of the transition density admits the factorized representation \eqref{ratio1}, with
\begin{eqnarray}
u(z,x) & = & \exp \left( \frac{(x-\theta \eta)^2}{2 \sigma^2 \theta} \right) D_{-z \theta}\bigg[ \left( \frac{2}{\sigma^2 \theta} \right)^{1/2} (\eta \theta - x) \bigg] \label{uOU} \\
u_1(z,y) & = & \frac{\Gamma(z \theta)}{(\sigma^2 \pi/\theta)^{1/2}} \exp \left( -\frac{(y-\theta \eta)^2}{2 \sigma^2 \theta} \right) D_{-z \theta}\bigg[ \left( \frac{2}{\sigma^2 \theta} \right)^{1/2} (y -\eta \theta) \bigg] \label{u1OU}
\end{eqnarray}
for $x < y$ and 
\begin{eqnarray}
v(z,x) & = & \exp \left( \frac{(x-\theta \eta)^2}{2 \sigma^2 \theta} \right) D_{-z \theta}\bigg[ \left( \frac{2}{\sigma^2 \theta} \right)^{1/2} (x-\eta \theta) \bigg] \label{vOU} \\
v_1(z,y) & = & \frac{\Gamma(z \theta)}{(\sigma^2 \pi/\theta)^{1/2}} \exp \left( -\frac{(y-\theta \eta)^2}{2 \sigma^2 \theta} \right) D_{-z \theta}\bigg[ \left( \frac{2}{\sigma^2 \theta} \right)^{1/2} (\eta \theta - y) \bigg] \label{v1OU} 
\end{eqnarray}
for $x > y$, 
where $D_{\nu}$ denotes the parabolic cylinder function \cite{lebedev1965special}
\begin{equation}
D_{\nu}(y) = 2^{\nu/2} \sqrt{\pi} e^{-y^2/4} \bigg( \frac{{ }_{1} F_{1}(-\frac{\nu}{2} ; \frac{1}{2} ; \frac{y^2}{2})}{\Gamma\left( \frac{1-\nu}{2}\right)} - \frac{y \sqrt{2}{ }_{1} F_{1}(\frac{1-\nu}{2} ; \frac{3}{2} ; \frac{y^2}{2})}{\Gamma\left( \frac{-\nu}{2}\right)} \bigg)
\label{cilinder}
\end{equation}
with ${}_1F_1(s;c;y)$ the Kummer function \eqref{confl}. Note that the parabolic cylinder function \eqref{cilinder} is such that 
\begin{equation}
D_{\nu}(y) = 2^{-\nu/2} e^{-y^2/4} \mathcal{H}_{\nu}\left(\frac{y}{\sqrt{2}}\right)
\label{rel}
\end{equation}
where $\mathcal{H}_{\nu}(y)$ is the Hermite function \cite{lebedev1965special}
\begin{equation}
\mathcal{H}_{\nu}(y)= 2^{\nu} \sqrt{\pi} \left( \frac{{ }_{1} F_{1}(-\frac{\nu}{2} ; \frac{1}{2} ; y^2)}{\Gamma\left( \frac{1-\nu}{2}\right)} - \frac{2 y \, { }_{1} F_{1}(\frac{1-\nu}{2} ; \frac{3}{2} ; y^2)}{\Gamma\left(- \frac{\nu}{2}\right)} \right).
\label{(F)}
\end{equation}
Thus, the functions in \eqref{uOU}-\eqref{v1OU} can be rewritten as 
\begin{eqnarray}
u(z,x) & = & 2^{\frac{z\theta}{2}}\,
\mathcal{H}_{-z\theta}\!\left(\frac{\eta\theta-x}{\sigma\sqrt{\theta}}\right)
\label{uOUH} \\
u_1(z,y) & = & \frac{\Gamma(z\theta)}{(\sigma^2\pi/\theta)^{1/2}}\,
2^{\frac{z\theta}{2}}\, \exp\!\left(-\frac{(y-\eta\theta)^2}{\sigma^2\theta}\right)\,
\mathcal{H}_{-z\theta}\!\left(\frac{y-\eta\theta}{\sigma\sqrt{\theta}}\right)
 \label{u1OUH}
\end{eqnarray}
for $x < y$ and 
\begin{eqnarray}
v(z,x) & = &2^{\frac{z\theta}{2}}\,
\mathcal{H}_{-z\theta}\!\left(\frac{x-\eta\theta}{\sigma\sqrt{\theta}}\right)
 \label{vOUH} \\
v_1(z,y) & = & \frac{\Gamma(z\theta)}{(\sigma^2\pi/\theta)^{1/2}}\,
2^{\frac{z\theta}{2}}\, \exp\!\left(-\frac{(y-\eta\theta)^2}{\sigma^2\theta}\right) \,
\mathcal{H}_{-z\theta}\!\left(\frac{\eta\theta-y}{\sigma\sqrt{\theta}}\right) \label{v1OUH} 
\end{eqnarray}
for $x > y.$  These representations will be used in the following to derive explicit expressions for moments and cumulants of the associated FPT rv's.

%%%%%%%%%%%%%%%%%%%%%%%%%%%%%%%%%%%%%
\subsection{\label{sec:level2.1}
One boundary FPT}
%%%%%%%%%%%%%%%%%%%%%%%%%%%%%%%%%%%%%
The Laplace transform of the FPT rv for the OU process \eqref{OU} has the following closed form expression for $z > 0$ 
\begin{equation}
\tilde{g}(z)= \begin{cases}
\exp \left\{ \frac{(x_0-\eta \theta)^2 - (S-\eta \theta)^2}{2 \sigma^2 \theta} \right\}
\frac{D_{-z \theta}\bigg[ \left( \frac{2}{\sigma^2 \theta} \right)^{1/2} (\eta \theta - x_0) \bigg]}{D_{-z \theta}\bigg[ \left( \frac{2}{\sigma^2 \theta} \right)^{1/2} (\eta \theta - S) \bigg]}, & x_0 < S \\
\exp \left\{ \frac{(x_0-\eta \theta)^2 - (S-\eta \theta)^2}{2 \sigma^2 \theta} \right\}
\frac{D_{-z \theta}\bigg[ \left( \frac{2}{\sigma^2 \theta} \right)^{1/2} (x_0 -\eta \theta) \bigg]}{D_{-z \theta}\bigg[ \left( \frac{2}{\sigma^2 \theta} \right)^{1/2} (S - \eta \theta) \bigg]}, & x_0 > S
\label{(LT)}
\end{cases}
\end{equation}
with $\tilde{g}(0)=1.$
This result can be obtained from the expression of the transition pdfs given in \cite{veestraeten2015inverse} applying formulas \eqref{ratio}. The expressions for $\eta=0$ are classical and can be found for instance in \cite{alili_patie}, \cite{ricciardi1988first} or \cite{MR1912205} (2.0.1 page 542).

In the special case  \(0 = S > x_0\), the inverse Laplace transform of $\tilde{g}(z)$ can be calculated to give the well-known closed-form solution (\cite{ricciardi1988first}):

\[
g(t,0 \mid x_0)
=
\frac{2|x_0|}{\sqrt{2\pi}}
\left(e^{2t}-1\right)^{-3/2}
e^{2t}
\exp\!\left[
-\frac{x_0^{2}}{2(e^{2t}-1)}
\right]
\]
for $\eta=0,\ \theta=1,\ \sigma=\sqrt2.$
However, up to suitable rescalings such that $S = \eta\theta$, this remains the only known case. 
In the general case, a different expression of the Laplace transform of the FPT pdf is given in the following proposition.
\begin{prop}
The Laplace transform of the FPT pdf of the OU process \eqref{OU} is
\begin{equation}
\tilde{g}(z) = \frac{ \mathcal{G}_{z \theta}[\xi(x_0)]}{\mathcal{G}_{z \theta}[\xi(S)]}
\label{(2)}
\end{equation}
where 
\begin{equation}
\mathcal{G}_{z \theta}(y) = 1 + 
\frac{1}{\Gamma\left(\frac{z \theta}{2} \right)} \sum_{m \geq 1} 
\Gamma \left( \frac{m + z \theta}{2} \right) \frac{(2 y)^m}{m!} \qquad y \in {\mathbb R}
\label{Gfunction}
\end{equation}
and $\xi ( \cdot)$ depends on the crossing direction:
\begin{equation}
\xi(y)=\begin{cases}
\frac{y - \eta \theta}{\sigma \sqrt{\theta}}  & x_0 < S \\
      \frac{\eta \theta-y}{\sigma \sqrt{ \theta}}  & x_0 > S.
\end{cases}
\label{h}
\end{equation}
\end{prop}
\begin{proof} 
 From \eqref{ratio}, taking into account \eqref{uOUH} and \eqref{vOUH}, the Laplace transform of the FPT pdf $g(t)$ can be written as
\begin{equation}
\tilde{g}(z) =  
\frac{ \mathcal{H}_{-z \theta}[-\xi (x_0)]}{\mathcal{H}_{-z \theta}[-\xi(S)]} 
\label{(3)}
\end{equation}
with $\xi( \cdot )$ given in \eqref{h}. 
Eq. \eqref{(2)} follows setting
\begin{equation}
\mathcal{G}_{z \theta}(y) = 2 \,  \mathcal{H}_{-z \theta}(-y) \frac{\Gamma(z \theta)}{\Gamma \left( \frac{z \theta}{2}\right)}
\label{defG}
\end{equation}
and recalling that \cite{lebedev1965special}
\begin{equation}
\mathcal{H}_{\nu}(y) = \frac{1}{2 \Gamma(-\nu)} \sum_{m\geq 0} \Gamma \left( \frac{m - \nu}{2} \right) 
\frac{(-2 y)^m}{m!}, \qquad y \in {\mathbb R}
\label{Hexp}
\end{equation}
where the  term $m=0$ in \eqref{Hexp} produces the constant $1$ in \eqref{Gfunction} after the normalization addressed in \eqref{defG}.
\end{proof}
\begin{rem}
Note that \eqref{(3)} and \eqref{Hexp} are in agreement with formulae (22) and (23) given in \cite{sato1978moments}, respectively, up to minor differences in notation.
\end{rem}
\begin{thm} \label{thm3.3}
The function ${\mathcal G}_{z \theta} (y)$ in \eqref{Gfunction} admits the following expansion as ogf \eqref{ordgf}
\begin{equation}
{\mathcal G}_{z \theta} (y) = 1 +
\sum_{r \geq 1}  J_r(y)
\bigg(\frac{z \theta}{2}\bigg)^r
\quad 
\hbox{\rm with} 
\quad 
J_r(y)= \sum_{n \geq 1} \left[ \sum_{m=0}^{r-1} \Gamma^{(m)} \left( \frac{n}{2} \right) \frac{\bar{a}_{r-m}}{m!} \right] \frac{(2y)^n}{n!}
\label{3.21}
\end{equation}
where $\Gamma^{(m)}$ denotes the $m$-th derivative of the Gamma function and the
coefficients $\{\bar a_k\}$ are given in \eqref{ak}.
\end{thm}
\begin{proof}
From \eqref{invgamma_gen} with $w=z\theta/2$ we have 
\begin{equation}
\frac{1}{\Gamma(z\theta/2)}
=
\sum_{r\ge1} \bar{a}_r\left(\frac{z\theta}{2}\right)^r,
\label{invgamma}
\end{equation}
with $\{\bar a_r\}$ given in \eqref{ak}. Moreover, using the Taylor expansion,
\begin{equation}
\Gamma\!\left(\frac{n+z\theta}{2}\right)
=
\sum_{k\ge0}
\Gamma^{(k)}\!\left(\frac n2\right)
\left(\frac{\theta}{2}\right)^k
\frac{z^k}{k!}.
\label{tay}
\end{equation}
Note that for every \(n\ge1\), \eqref{tay} holds for \(|z|<n/\theta\). Thus \(|z|<1/\theta\) is a common disk of convergence. For $|z\theta/2|\le\rho<1/2,$
$$
\left|\Gamma\!\left(\frac{n+z\theta}{2}\right)\right|
\le \Gamma(n/2-\rho)+\Gamma(n/2+\rho).
$$
After multiplication by $|2y|^n/n!,$ the bound is summable by the ratio test applied separately to even and odd $n.$ Thus the series converges locally uniformly, and its Taylor coefficients can be extracted term by term. Now, rewrite \eqref{invgamma} as an egf:
\begin{equation}
\frac{1}{\Gamma(z\theta/2)}
=
\sum_{k\ge0}
k!\,\bar{a}_k\left(\frac{\theta}{2}\right)^k
\frac{z^k}{k!},
\qquad \bar{a}_0=0.
\label{invgamma1}
\end{equation}

By the Cauchy product for egfs \eqref{Cauchyproductegf}, we obtain
\[
\Gamma\!\left(\frac{n+z\theta}{2}\right)
\frac{1}{\Gamma(z\theta/2)}
=
\sum_{r\ge0} c_{r,n}\frac{z^r}{r!},
\]
where $c_{0,n}=0$ and, for $r\ge1$,
\[
c_{r,n}
=
\left(\frac{\theta}{2}\right)^r
\sum_{k=1}^{r}
\binom{r}{k}
k!\,\bar a_k\,
\Gamma^{(r-k)}\!\left(\frac n2\right)
\]
as $\bar{a}_0=0.$ Therefore
$
\mathcal G_{z\theta}(y)
=
1+
\sum_{r\ge1}
\left[
\sum_{n\ge1}
c_{r,n}\frac{(2y)^n}{n!}
\right]
\frac{z^r}{r!}.
$
Substituting $c_{r,n}$ gives
\[
\mathcal G_{z\theta}(y)
=
1+
\sum_{r\ge1}
\left[
\sum_{n\ge1}
\sum_{k=1}^{r}
\binom{r}{k}
k!\,\bar a_k\,
\Gamma^{(r-k)}\!\left(\frac n2\right)
\frac{(2y)^n}{n!}
\right]
\left(\frac{\theta}{2}\right)^r
\frac{z^r}{r!}.
\]

Using
$
\binom{r}{k} k!/r!
=1/(r-k)!,$ 
we obtain
\[
\mathcal G_{z\theta}(y)
=
1+
\sum_{r\ge1}
\left[
\sum_{n\ge1}
\sum_{k=1}^{r}
\Gamma^{(r-k)}\!\left(\frac n2\right)
\frac{\bar a_k}{(r-k)!}
\frac{(2y)^n}{n!}
\right]
\left(\frac{z\theta}{2}\right)^r.
\]

Finally, setting $m=r-k$, we get
\eqref{3.21}. 
\end{proof}
Since $\mathcal G_{z\theta}(y)$ in \eqref{3.21} admits an ogf expansion, closed-form expressions for the FPT moments of the OU process \eqref{OU} are provided by \eqref{momTo}, with 
$$\tilde \pi_{r}(y) = \left\{ \begin{array}{rl} 
J_r \bigg( \frac{y - \eta \theta}{\sigma \sqrt{ \theta}} \bigg) \frac{\theta^r}{2^r} & \,\, \hbox{if} \,\,  x_0 < S \\
J_r \bigg( \frac{\eta \theta - y}{\sigma \sqrt{ \theta}} \bigg) \frac{\theta^r}{2^r} & \,\, \hbox{if} \,\,  x_0 > S
\end{array} \right..$$ 
Analytical expressions for the FPT cumulants are given by Proposition~\ref{prop2.6}.
Alternatively, the FPT moments can be computed recursively using \eqref{recgord}.
%-----------------------------------------------------------
\subsection{Two-boundary FET}
%------------------------------------------------------------
For the OU process, the Laplace transform of the FET density associated with the exit from a strip bounded by two constant boundaries is given in \cite[page 548]{MR1912205} in terms of parabolic cylinder functions. The following theorem rewrites it in a form suited to our approach, expressing both $u$ and $v$ in \eqref{LT2barriere} through the function $\mathcal{G}_{z \theta}(y)$  in \eqref{3.21}.
\begin{thm}
For $z>0$, the Laplace transform of the FET pdf of the OU process in \eqref{OU} is
\begin{equation}
\tilde{g}(z) =
\frac{
v^*(z,x_0)\bigl[u^*(z,a)-u^*(z,b)\bigr]
-
u^*(z,x_0)\bigl[v^*(z,a)-v^*(z,b)\bigr]
}{
u^*(z,a)v^*(z,b)-u^*(z,b)v^*(z,a)
},
\label{LT2barriereOU}
\end{equation}
with
\begin{equation}
u^*(z,y)=\mathcal{G}_{z\theta}\!\left(\frac{y-\eta\theta}{\sigma\sqrt\theta}\right),
\qquad
v^*(z,y)=\mathcal{G}_{z\theta}\!\left(\frac{\eta\theta-y}{\sigma\sqrt\theta}\right)
\label{u*v*}
\end{equation}
where $\mathcal{G}_{z \theta}(y)$ is given in \eqref{3.21}.
\end{thm}
\begin{proof}
From \eqref{defG} and taking into account \eqref{uOUH} and \eqref{vOUH}, the functions $u(z,y)$ and $v(z,y)$ in \eqref{LT2barriere} can be rewritten as 
$$
u(z,y)=2^{\frac{z\theta}{2}-1} \mathcal{G}_{z \theta}\bigg( \frac{y-\eta \theta}{\sigma \sqrt{\theta}}\bigg) \frac{\Gamma(\frac{z \theta}{2})}{\Gamma(z \theta)}, \quad
v(z,y)=2^{\frac{z\theta}{2}-1} \mathcal{G}_{z \theta}\bigg( \frac{\eta \theta - y}{\sigma \sqrt{\theta}}\bigg) \frac{\Gamma(\frac{z \theta}{2})}{\Gamma(z \theta)}.
$$
The result follows by substituting the above expressions into \eqref{LT2barriere} and simplifying common factors. 
\end{proof} 
Closed-form expressions of the two-boundary FET moments for the OU process \eqref{OU} are given in Theorem \ref{2.13} setting
$$ \tilde{u}_m(y)= J_m\left(\frac{y - \eta \theta}{\sigma \sqrt{\theta}}\right) \frac{\theta^m}{2^m}, \qquad \tilde{v}_m(y)= J_m\left(\frac{\eta \theta - y}{\sigma \sqrt{\theta}}\right) \frac{\theta^m}{2^m},$$
since $g_{2,1}(a,b)=\tilde u_1(a)-\tilde u_1(b)\mathbf{-}\tilde v_1(a)+\tilde v_1(b) = \frac{\theta}{2}\bigl[F(s_a)-F(s_b)\bigr]<0$ with $s_y=(y-\eta\theta)/(\sigma\sqrt{\theta})$ and 
$F(s)=J_1(s)-J_1(-s).$ 
Note that both the numerator and the denominator of \eqref{LT2barriereOU} vanish at $z=0$. The value $\tilde g(0)=1$ follows  from \eqref{newratio} as
$\tilde g(0)=H_1(0)/H_2(0)=$ $g_{1,1}(x_0,a,b)/g_{2,1}(a,b)=1$. Alternatively, the FET moments can
be obtained using the recursion \eqref{momT2ord}. The FET cumulants are given in Corollary \ref{2.14}.
\begin{rem}[CIR process] 
As regards the Laplace transform of the FET  pdf in the presence of two constant barriers, unlike the OU process, in the case of the CIR process, plugging the functions $u$ and $v$ into $\tilde g$ in \eqref{LT2barriere} does not lead to any simplification of the functions $R_1$ and $R_2$ \eqref{H1H2}. Therefore, the FET cumulants can be obtained from Corollary \ref{cor5.4} with $\tilde{u}_i(y)$ in \eqref{uiFel} and $\tilde{v}_i(y)=i!\mathcal D_i(\chi,\theta,y)/\kappa^i$ in
\eqref{vexp}.
\end{rem}

%\section{Conclusions}
\appendix
\section{Formal power series identities}
\label{app:formal_series}

We collect here the formal power series identities \cite{Comtet1974} used throughout the paper.
We distinguish between exponential generating functions and ordinary generating
functions.

An exponential generating function (egf) is written as
\begin{equation}
A(z)=\sum_{n\ge0}a_n\frac{z^n}{n!},
\label{expgf}
\end{equation}
whereas an ordinary generating function (ogf) is written as
\begin{equation}
A(z)=\sum_{n\ge0}a_n z^n.
\label{ordgf}
\end{equation}
In both cases the coefficient $a_0$ is allowed to be different from $1$.
If $a_0=1$, the formulas below reduce to the so-called normalized forms. 

\subsection{Cauchy products}
If $A(z)$ and $C(z)$ are egfs \eqref{expgf} with coefficients $\{a_n\}$ and $\{c_n\}$
respectively, then 
\begin{equation}
A(z)C(z)=\sum_{n\ge0}d_n\frac{z^n}{n!},
\qquad
d_n=\sum_{j=0}^n \binom{n}{j}a_jc_{n-j}.
\label{Cauchyproductegf}
\end{equation}
If instead $A(z)$ and $C(z)$ are ogfs
\eqref{ordgf} then
\begin{equation}
A(z)C(z)=\sum_{n\ge0}d_n z^n,
\qquad
d_n=\sum_{j=0}^n a_jc_{n-j}.
\label{Cauchyproductogf}
\end{equation}

\subsection{Bell polynomials}
The partial exponential and ordinary Bell polynomials $B_{n,k}$ are defined respectively by
\begin{equation}
B_{n,k}(x_1,\ldots,x_{n-k+1})
=
\sum
\frac{n!}{m_1!\,m_2!\cdots m_{n-k+1}!}
\prod_{j=1}^{n-k+1}
\left(\frac{x_j}{j!}\right)^{m_j},
\label{def_expBp}
\end{equation}
and
\begin{equation}
B^{(o)}_{n,k}(x_1,\ldots,x_{n-k+1})
=
\sum
\frac{k!}{m_1!\,m_2!\cdots m_{n-k+1}!}
\prod_{j=1}^{n-k+1}
x_j^{\,m_j},
\label{def_ordBp}
\end{equation}
where the sum is taken over all sequences of nonnegative integers
$(m_1,\ldots,m_{n-k+1})$ satisfying
$\sum_{j=1}^{n-k+1} m_j = k, \sum_{j=1}^{n-k+1} j\,m_j = n.
$ We use the conventions
$$
B_{0,0}=1,
\quad
B_{n,0}=0, \quad B^{(o)}_{0,0}=1,
\quad
B^{(o)}_{n,0}=0 \quad  (n\ge1).
$$
In particular we have
\begin{equation}
\left(
\sum_{j\ge1} x_j z^j
\right)^r
=
\sum_{n\ge r}
 B^{(o)}_{n,r}(x_1,\ldots,x_{n-r+1})z^n.
 \label{pow_ord}
\end{equation}

The  complete (exponential) Bell polynomials $\{Y_n\}$ are defined as 
\begin{equation}
\exp\left\{
{\sum_{j\ge1}x_j\frac{z^j}{j!}}
\right\}
=
\sum_{k\ge0}
Y_k(x_1,\ldots,x_k)\frac{z^k}{k!},
\label{defCBp}
\end{equation}
where
\begin{equation}
{Y_k(x_1,\ldots,x_k)}
=
\sum_{i=0}^{k}
B_{k,i}(x_1,\ldots,x_{k-i+1})
\label{cBp}
\end{equation}
with $Y_0=1$ and $\{B_{n,k}\}$ the partial exponential Bell polynomials 
\eqref{def_expBp}.

\subsection{Multiplicative inverse of egfs and ogfs}
Suppose $A(0)=a_0 \ne 0.$
The multiplicative inverse of the egf \eqref{expgf} is an egf with coefficients
\begin{equation}
q_n
= \frac{1}{a_0}
\sum_{k=0}^n
\frac{{k!} (-1)^k}{a_0^{k}}
B_{n,k}(a_1,\ldots,a_{n-k+1}),
\qquad n\ge0,
\label{inv_exp}
\end{equation}
where $\{B_{n,k}\}$ are the partial exponential Bell polynomials \eqref{def_expBp}. The multiplicative inverse of the ogf \eqref{ordgf} is an ogf with coefficients
\begin{equation}
q_n
=
\frac{1}{a_0}
\sum_{k=0}^n
\frac{(-1)^k}{a_0^k}
B^{(o)}_{n,k}(a_1,\ldots,a_{n-k+1}),
\qquad n\ge0,
\label{inv_ord}
\end{equation}
where $\{B^{(o)}_{n,k}\}$ are the partial ordinary Bell polynomials \eqref{def_ordBp}.
In both cases $q_0=1/a_0$.

\subsection{Logarithmic polynomials for egfs and ogfs} 
Suppose $A(0)=a_0 > 0.$ 
If $A(z)$ is the egf \eqref{expgf}, then
\begin{equation}
\log A(z)
=
\log a_0
+
\sum_{n\ge1}
P_n(a_0,a_1,\ldots,a_n)\frac{z^n}{n!}, \label{logexp}   
\end{equation}
where $P_n$ is the $n$-th logarithmic (partition) polynomial
\begin{equation}
P_n(a_0,a_1,\ldots,a_n)
=
\sum_{k=1}^n
\frac{(-1)^{k-1}(k-1)!}{a_0^k}
B_{n,k}(a_1,\ldots,a_{n-k+1}).
\label{lppegf}
\end{equation}
and $\{B_{n,k}\}$ are the partial exponential Bell polynomials \eqref{def_expBp}. 
If $A(z)$ is the ogf \eqref{ordgf}, then
\begin{equation}
\log A(z)
=
\log a_0
+
\sum_{n\ge1}
P^{(o)}_n(a_0,a_1,\ldots,a_n)\, z^n,
\label{logord}    
\end{equation} 
where $P^{(o)}_n$ is the $n$-th ordinary logarithmic polynomial
\begin{equation}
P^{(o)}_n(a_0,a_1,\ldots,a_n)
=
\sum_{k=1}^n
\frac{(-1)^{k-1}}{k\,a_0^k}
B^{(o)}_{n,k}(a_1,\ldots,a_{n-k+1})
\label{lppogf}
\end{equation}
and $\{B^{(o)}_{n,k}\}$ are the  partial ordinary Bell polynomials \eqref{def_ordBp}.
Since $B_{n,k}$ and $B^{(o)}_{n,k}$ are homogeneous of degree $k$, the polynomials
\eqref{lppegf} and \eqref{lppogf} are homogeneous of degree $0$, i.e.
$P_n(a_0,\dots,a_n)=P_n(1,a_1/a_0,\dots,a_n/a_0)$, and similarly for $P^{(o)}_n$.
Hence, for any $a_0\neq 0$, not necessarily positive,
\begin{equation}
\log\frac{A(z)}{a_0}=\sum_{n\ge1}P_n(a_0,\dots,a_n)\frac{z^n}{n!}
\quad\text{(egf)},\qquad
\log\frac{A(z)}{a_0}=\sum_{n\ge1}P^{(o)}_n(a_0,\dots,a_n)\,z^n
\quad\text{(ogf)}.
\label{lognorm}
\end{equation}
\section*{Statement on AI use}
The ideas and the technical content of this paper were conceived and developed by the authors before generative AI tools based on large language models became widely available. Such tools did not contribute conceptually to the development of the ideas presented here, nor to the mathematical arguments or results. AI-based tools were used only for proofreading of the manuscript. The authors take full responsibility for the mathematical arguments, the validity of the results, and all the content presented in this paper.
\section*{Acknowledgements}
E.D.N. and G.D. are members of the INdAM research groups GNCS and GNAMPA, respectively.

\end{document}